\documentclass[a4paper,11pt]{amsart}
\usepackage{amssymb,latexsym,bm}
\usepackage{xcolor}
\usepackage{float}
\usepackage{ulem}
\usepackage[all]{xy}
\usepackage{array}
\usepackage{url}

\usepackage{tikz}
\usetikzlibrary{decorations.markings,calc}
\usetikzlibrary{intersections,backgrounds}
\theoremstyle{plain}
\newtheorem{thm}{Theorem}[section]

\newtheorem{prop}[thm]{Proposition}
\newtheorem{lem}[thm]{Lemma}

\theoremstyle{definition}
\newtheorem{dfn}[thm]{Definition}
\newtheorem{rem}[thm]{Remark}

\newtheorem{exa}[thm]{Example}
\newtheorem{quest}[thm]{Question}
\numberwithin{equation}{section}
\usepackage{todonotes}

\newcommand{\Z}{\mathbb{Z}}
\newcommand{\M}{\mathcal{M}_2}
\newcommand{\Mp}{\mathcal{M}_{2,*}}
\newcommand{\Mz}{\mathcal{M}_{0,6}}
\newcommand{\RC}{\mathcal{RC}}
\tikzset{every picture/.style={line width=1pt}}
\tikzset{->-/.style 2 args={
    postaction={decorate},
    decoration={markings, mark=at position #1 with {\arrow[thick, #2]{>}}}
    },
    ->-/.default={0.5}{}
}
\usepackage{hyperref}
\begin{document}
\title[Surface automorphisms arising from a polygonal schema]{Surface automorphisms arising from a polygonal schema --- a genus-two example}

\author[A. Chikanari]{Akiho Chikanari}
\address{Department of Mathematics, Tsuda University, 2-1-1 Tsuda-machi, Kodaira-shi, Tokyo
187-8577, Japan}
\email{md2661ca@gm.tsuda.ac.jp}
\author[S. Hirose]{Susumu Hirose}
\address{Department of Mathematics, Faculty of Science and Technology, Tokyo University of Science, Noda, Chiba 278-8510, Japan}
\email{hirose-susumu@rs.tus.ac.jp}
\author[Y. Kuno]{Yusuke Kuno}
\address{Department of Mathematics, Tsuda University, 2-1-1 Tsuda-machi, Kodaira-shi, Tokyo 187-8577, Japan}
\email{kunotti@tsuda.ac.jp}
\author[G. Nakamura]{Gou Nakamura}
\address{Center for General Education, Aichi Institute of Technology, 1247 Yakusa-cho, Toyota 470-0392, Japan}
\email{gou@aitech.ac.jp}

\date{}

\begin{abstract}
We present a genus-two example of the study of \linebreak self-homeomorphisms of a surface arising from its polygonal schema, namely a presentation of the surface as the quotient of a polygon.
As a by-product, we obtain a fairly simple presentation of the odd spin mapping class group of genus two in terms of periodic generators.
\end{abstract}



\maketitle

\section{Introduction} \label{sec:intro}

\subsection*{Polygonal schema}

In two-dimensional topology, it is often useful to represent a closed surface
as a polygon with its edges identified in pairs, where the identification is specified by labels and orientations attached to the edges.
Following Stillwell~\cite{Still}, we begin with the following definition.

\begin{dfn}
A {\it polygonal schema} consists of the following data: 
\begin{enumerate}
\item a polygon $P$ with even number of edges;
\item the edges of $P$ are oriented and labeled by a finite set $L$;
\item for each label $l \in L$, there are exactly two edges of $P$ labeled with $l$.
\end{enumerate}
\end{dfn}

To simplify notation, the symbol for a polygonal schema is borrowed from that of the underlying polygon.
Given a polygonal schema $P$, one can associate a closed surface $\Sigma_P$ with it by identifying every pair of edges with the same label in an orientation-preserving way.

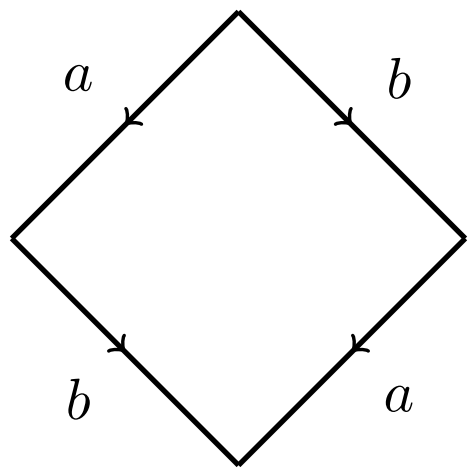
\begin{figure}[h]
\begin{tikzpicture}[scale=0.5]
\draw[->-] (90:3) -- (180:3);
\draw[->-] (180:3) -- (270:3);
\draw[->-] (0:3) -- (270:3);
\draw[->-] (90:3) -- (0:3);
\node at (135:3) {$a$};
\node at (225:3) {$b$};
\node at (315:3) {$a$};
\node at (45:3) {$b$};
\end{tikzpicture}
\caption{A polygonal schema of torus.}
\label{fig:T}
\end{figure}

Figure~\ref{fig:T} shows a standard example: this polygonal schema is a 4-gon with the set of labels being $L = \{ a,b\}$, and the associated surface is a torus.

\subsection*{Cut-and-paste and rotation operations}
One can modify a given polygonal schema through a cut-and-paste process, namely cutting the polygon along a suitably chosen diagonal into two pieces and regluing them along a pair of edges of the polygon. 
This operation is very familiar to topologists.
For instance, it is used to give a proof of the classification theorem for surfaces, where the crucial step is to successively modify a given polygonal schema until one gets one of the ``standard'' schemata, each of which corresponds to a connected sum of tori or projective planes. 

There are polygonal schemata that admit cut-and-paste operations leaving the initial schema unchanged, up to relabeling of the edges. 
Such operations define self-homeomorphisms of the surface associated with the schema. 
Also, some schemata are equipped with rotational symmetries, which induce self-homeomorphisms of the associated surfaces. 
Here we consider self-homeomorphisms of the surface (surface automorphisms) up to isotopy, and our main general question is the following. 

\begin{quest} \label{quest:main}
Given a polygonal schema of a closed surface, study the subgroup of the mapping class group of the surface generated by all possible cut-and-paste and rotation operations to the schema. 
\end{quest}

\begin{exa} \label{ex:torus} 
As a warm-up, consider the polygonal schema of a torus in Figure~\ref{fig:T}.
Cutting it along the horizontal diagonal (which we call $c$ and orient leftward), rotating the resulting two pieces and regluing them along the edges labeled by $a$, we obtain another polygonal schema combinatorially equivalent to the initial one; see the first line of Figure~\ref{fig:ST}.
The terminal schema can be identified with the initial one in an obvious way (where we use parallel translation). 
This operation naturally defines a self-homeomorphism of the torus of order three, which we denote by $S$.
What is more, the $\pi/2$ counter-clockwise rotation of the schema induces another self-homeomorphism of order four, which we denote by $T$.
See the second line of Figure~\ref{fig:ST}.
\begin{figure}[h]
\[
\xymatrix{
\begin{tikzpicture}[scale=0.4, baseline=0]
\draw[->-] (90:3) -- (180:3);
\draw[->-] (180:3) -- (270:3);
\draw[->-] (0:3) -- (270:3);
\draw[->-] (90:3) -- (0:3);
\node at (135:3) {$a$};
\node at (225:3) {$b$};
\node at (315:3) {$a$};
\node at (45:3) {$b$};
\draw[dotted, ->-] (0:3) -- (180:3);
\node at (0,0.7) {$c$};
\end{tikzpicture} \ar@/^4pc/[rrr]^S \ar[r]_{\text{cut}}
& 
\begin{tikzpicture}[scale=0.3, baseline=0.2]
\begin{scope}[shift={(0,1)}]
\draw[->-] (90:3) -- (180:3);
\draw[->-] (90:3) -- (0:3);
\draw[->-] (0:3) -- (180:3);
\node at (-1,-0.7) {$c$};
\node at (45:3) {$b$};
\node at (135:3) {$a$};
\end{scope}
\begin{scope}[shift={(0,-1)}]
\draw[->-] (0:3) -- (270:3);
\draw[->-] (180:3) -- (270:3);
\draw[->-] (0:3) -- (180:3);
\node at (1,0.7) {$c$};
\node at (225:3) {$b$};
\node at (315:3) {$a$};
\end{scope}
\end{tikzpicture} \ar[r]_{\cong}
&
\begin{tikzpicture}[scale=0.3, baseline=0.2]
\begin{scope}[shift={(0,1)}]
\draw[->-] (180:3) -- (90:3);
\draw[->-] (90:3) -- (0:3);
\draw[->-] (180:3) -- (0:3);
\node at (-1,-0.7) {$a$};
\node at (45:3) {$c$};
\node at (135:3) {$b$};
\end{scope}
\begin{scope}[shift={(0,-1)}]
\draw[->-] (270:3) -- (0:3);
\draw[->-] (180:3) -- (270:3);
\draw[->-] (180:3) -- (0:3);
\node at (1,0.7) {$a$};
\node at (225:3) {$c$};
\node at (315:3) {$b$};
\end{scope}
\end{tikzpicture} \ar[r]_{\text{paste}}
&
\begin{tikzpicture}[scale=0.4, baseline=0]
\draw[->-] (180:3) -- (90:3);
\draw[->-] (180:3) -- (270:3);
\draw[->-] (270:3) -- (0:3);
\draw[->-] (90:3) -- (0:3);
\node at (135:3) {$b$};
\node at (225:3) {$c$};
\node at (315:3) {$b$};
\node at (45:3) {$c$};
\draw[dotted, ->-] (180:3) -- (0:3);
\node at (0,0.7) {$a$};
\end{tikzpicture} \\
\begin{tikzpicture}[scale=0.4, baseline=0]
\draw[->-] (90:3) -- (180:3);
\draw[->-] (180:3) -- (270:3);
\draw[->-] (0:3) -- (270:3);
\draw[->-] (90:3) -- (0:3);
\node at (135:3) {$a$};
\node at (225:3) {$b$};
\node at (315:3) {$a$};
\node at (45:3) {$b$}; 
\node at (0,2) {$\bullet$};
\end{tikzpicture} \ar[rrr]^T
& & &
\begin{tikzpicture}[scale=0.4, baseline=0]
\draw[->-] (180:3) -- (90:3);
\draw[->-] (180:3) -- (270:3);
\draw[->-] (270:3) -- (0:3);
\draw[->-] (90:3) -- (0:3);
\node at (135:3) {$b$};
\node at (225:3) {$a$};
\node at (315:3) {$b$};
\node at (45:3) {$a$};
\node at (-2,0) {$\bullet$};
\end{tikzpicture}
}
\]
\caption{Self-homeomorphisms of a torus arising from a cut-and-paste process and a $\pi/2$-rotation. In the middle arrow of the first line, we rotate two triangles counterclockwise by $2\pi/3$. }
\label{fig:ST}
\end{figure}
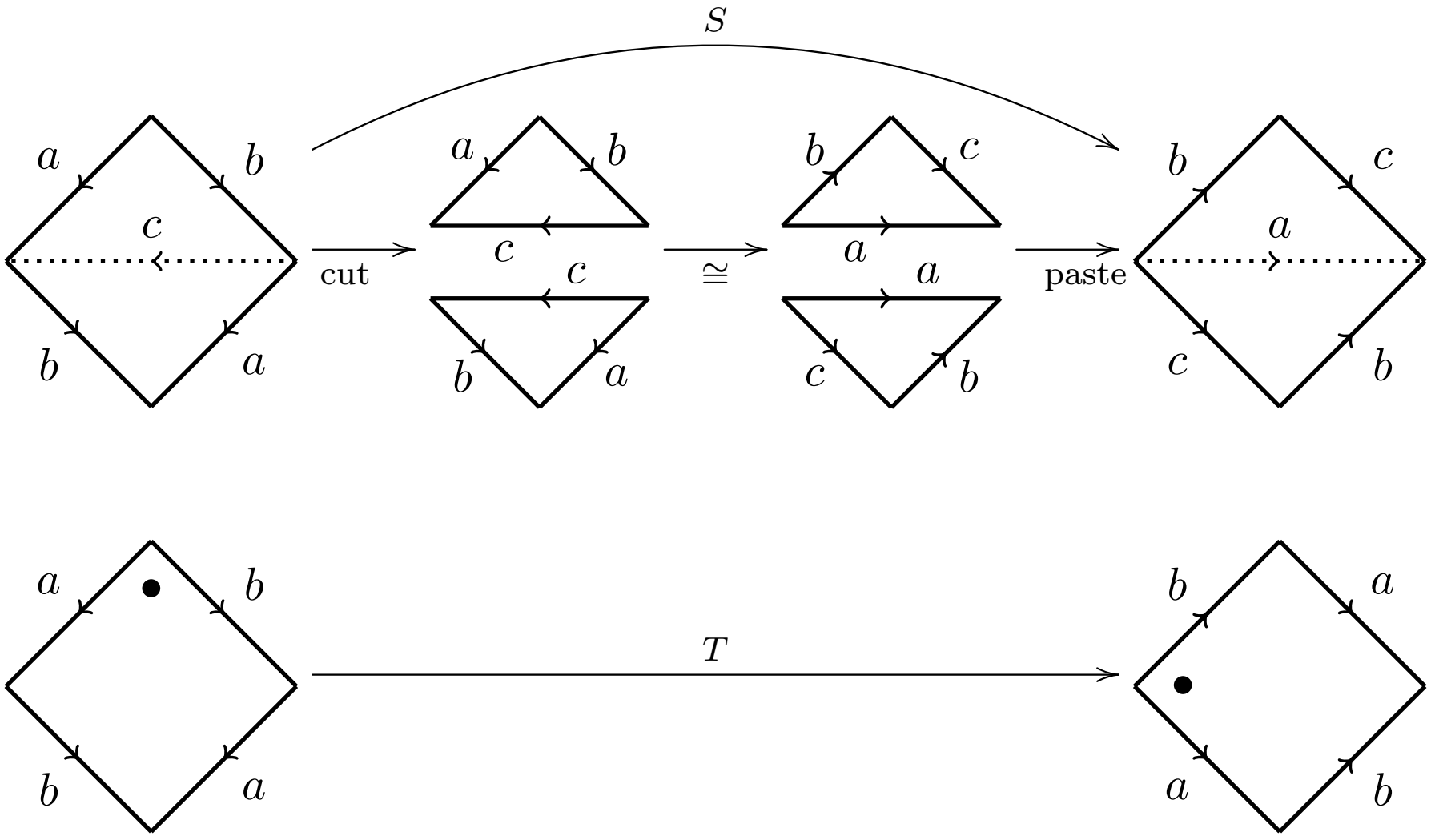

Recall that the mapping class group of a torus is isomorphic to ${\rm SL}(2;\Z)$ through the action on the first homology of the surface.
The oriented edges labeled by $a$ and $b$ define a basis for the first homology, and the actions of $S$ and $T$ with respect to this basis are given by $S = \begin{pmatrix} -1 & -1 \\ 1 & 0 \end{pmatrix}$ and $T = \begin{pmatrix} 0 & -1 \\ 1 & 0 \end{pmatrix}$.
One can easily verify that $S$ and $T$ give rise to a presentation of the whole mapping class group: 
\[
{\rm SL}(2; \Z) \cong \langle S, T \mid S^3 = T^4 = 1, S T^2 = T^2 S \rangle.
\]
\end{exa}

\subsection*{The purpose of this paper: a genus-two example}
We study a particular example in detail, hoping that Question~\ref{quest:main} is interesting and meaningful.
Our example originates from the work of the fourth-named author~\cite{Nak} and can be thought of as a generalization of Example~\ref{ex:torus} to genus two.
The polygonal schema that we consider is an octagon, and the corresponding surface is oriented and of genus two (see Section~2).
Our result is summarized as follows.

\begin{enumerate}
\item
The group generated by cut-and-paste and rotation operations to our schema coincides with the odd spin mapping class group of genus two (Theorem~\ref{thm:RC=M[q]}).

\item 
We find several relations satisfied by the cut-and-paste and rotation generators and show their sufficiency (Proposition~\ref{prop:ro-rel} and Theorem~\ref{thm:suffi}).
\end{enumerate}

As a by-product, we obtain a fairly simple finite presentation of the odd spin mapping class group of genus two in terms of two periodic generators (Theorem~\ref{thm:suffi}).
Returning to a more general setting, asking the converse of Question~\ref{quest:main} would be also interesting.

\begin{quest} \label{quest:main2}
Which subgroups of the mapping class group do admit descriptions in terms of cut-and-paste and rotation operations to suitable polygonal schemata?
\end{quest}

In this paper, we limit ourselves to a particular example of a closed orientable surface of genus two.
There are several possible directions for generalization: to surfaces of higher genus, to non-orientable surfaces, and to surfaces with marked points or boundary components.
We plan to discuss some of these in future work.

\subsection*{Convention}
We end this section with a few more definitions on polygonal schema and our convention about mapping class groups.

\subsubsection*{Combinatorial equivalence for polygonal schemata}

\begin{dfn}
Let $P$ and $P'$ be polygonal schemata.
A combinatorial equivalence from $P$ to $P'$ is a homeomorphism $\chi \colon P \to P'$ mapping edges to edges such that
\begin{enumerate}
    \item $\chi$ maps every pair of edges of $P$ with the same label to a pair of edges of $P'$ with the same label;
    \item $\chi$ respects the orientation of edges in the following sense.
    Suppose that $e_1$ and $e_2$ are edges of $P$ with the same label.
    Then $\chi|_{e_1}$ is orientation-preserving if and only if $\chi|_{e_2}$ is orientation-preserving. 
\end{enumerate}
\end{dfn}

Any combinatorial equivalence $\chi$ induces a homeomorphism between the associated surfaces: $\overline{\chi}\colon \Sigma_P \overset{\cong}{\to} \Sigma_{P'}$. 
We say that $P$ and $P'$ are combinatorially equivalent if there is a combinatorial equivalence from $P$ to $P'$.

In this paper, we only consider orientable surfaces.
The orientation of polygonal schemata in figures is always induced from the blackboard orientation, and it descends to the orientation of the associated surfaces.
All combinatorial equivalences that we consider will be orientation-preserving.

\subsubsection*{Mapping class group, Dehn twist, and half twist}
The mapping class group of an oriented surface is the group of isotopy classes of orientation-preserving self-homeomorphisms of the surface.
The group product is induced by composition of homeomorphisms, $(f_1,f_2) \mapsto f_1f_2 = f_1 \circ f_2$.
When the surface has a non-empty boundary or marked points, we require self-homeomorphisms and isotopies to fix the boundary pointwise and the marked points setwise.

\begin{figure}[h]
\[
\xymatrix{
\begin{tikzpicture}[baseline=0, xscale=0.6, yscale=0.6]
\draw (0,2) circle[x radius=1,y radius=0.3];
\draw (-1,-2) arc[x radius=1,y radius=0.3, start angle=180, end angle=360];
\draw[dashed] (1,-2) arc[x radius=1,y radius=0.3, start angle=0, end angle=180];
\draw (1,-2) -- (1,2);
\draw (-1,-2) -- (-1,2);
\node[below] at (0,-2.5) {$A$};
\node[left] at (-1, 0) {$C$};
\draw (-1,0) arc[x radius=1,y radius=0.3, start angle=180, end angle=360];
\draw[dashed] (1,0) arc[x radius=1,y radius=0.3, start angle=0, end angle=180];
\draw[line width=0.5pt] (0,-2.3) -- (0,1.7);
\fill (0,-2.3) circle[radius=2pt];
\fill (0,1.7) circle[radius=2pt];
\end{tikzpicture} \quad 
\ar[r]^{t_C}
&
\quad \begin{tikzpicture}[baseline=0, xscale=0.6, yscale=0.6]
\draw (0,2) circle[x radius=1,y radius=0.3];
\draw (-1,-2) arc[x radius=1,y radius=0.3, start angle=180, end angle=360];
\draw[dashed] (1,-2) arc[x radius=1,y radius=0.3, start angle=0, end angle=180];
\draw (1,-2) -- (1,2);
\draw (-1,-2) -- (-1,2);
\draw (-1,0) arc[x radius=1,y radius=0.3, start angle=180, end angle=360];
\draw[dashed] (1,0) arc[x radius=1,y radius=0.3, start angle=0, end angle=180];
\draw[line width=0.5pt] (0,-2.3) to[bend left=20] (1,-0.7);
\draw[line width=0.5pt, dashed] (1,-0.7) to[bend right=20] (-1,0.7);
\draw[line width=0.5pt] (-1,0.7) to[bend right=20] (0,1.7);
\fill (0,-2.3) circle[radius=2pt];
\fill (0,1.7) circle[radius=2pt];
\end{tikzpicture} \quad 
&
\begin{tikzpicture}[baseline=0, scale=1]
\draw (0,0) circle[radius=1];
\fill (-0.4,0) circle[radius=2pt];
\fill (0.4,0) circle[radius=2pt];
\node at (0,-1.5) {$\Delta$};
\draw (-0.4,0) -- (0.4,0);
\node at (0,0.3) {$\gamma$};
\draw[dashed, line width=0.5pt] (-1,0) -- (-0.4,0);
\draw[dashed, line width=0.5pt] (1,0) -- (0.4,0);
\end{tikzpicture} \quad 
\ar[r]^{h_{\gamma}}
&
\quad \begin{tikzpicture}[baseline=0, scale=1]
\draw (0,0) circle[radius=1];
\fill (-0.4,0) circle[radius=2pt];
\fill (0.4,0) circle[radius=2pt];
\draw (-0.4,0) -- (0.4,0);
\draw[dashed, line width=0.5pt] (-1,0) ..controls(-0.2,-0.7)..(0.4,0);
\draw[dashed, line width=0.5pt] (1,0) ..controls(0.2,0.7)..(-0.4,0);
\end{tikzpicture}
}
\]
\caption{Dehn twist and half twist. The orientation of $A$ is induced from the Cartesian product structure. For $\Delta$, we adopt the blackboard orientation.}
\label{fig:DTHT}
\end{figure}
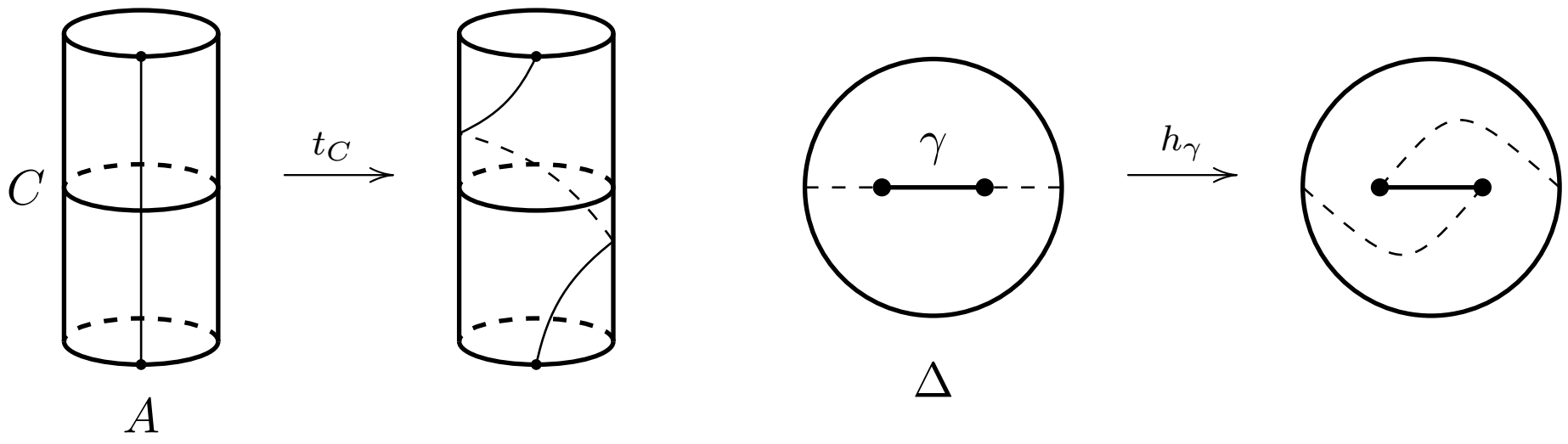

Let $C$ be a simple closed curve in an oriented surface.
The (right) handed Dehn twist $t_C$ along $C$ is a self-homeomorphism of the surface defined by cutting the surface along $C$, rotating it, and gluing it back.
For definiteness we give a local model in Figure~\ref{fig:DTHT}, where $C = (\mathbb{R}/\Z) \times \{ 0\}$ is the core of the annulus $A = (\mathbb{R}/\Z) \times [-1,1]$ and $t_C$ is given by $t_C(\theta,t) = (\theta + (t+1)/2, t)$. 

Let $\gamma$ be a simple arc in a marked oriented surface which meets the marked points only its endpoints.
The (positive) half twist along $\gamma$ is a self-homeomorphism $h_{\gamma}$ of the surface defined by twisting a small disk neighborhood of $\gamma$ by $180^{\circ}$ counterclockwise. 
A local model is given in Figure~\ref{fig:DTHT}.
Note that the twice-marked disk $\Delta$ can be identified with the quotient space $A/\langle \iota \rangle$, where $\iota$ is an involution given by $\iota(\theta,t) = (-\theta, -t)$.
The fixed points of $\iota$ are $(0,0)$ and $(1/2,0)$, which correspond to the two marked points in $\Delta$.
In our local models, $t_{\gamma}$ commutes with $\iota$ and induces a self-homeomorphism of $\Delta = A/\langle \iota \rangle$, which one can arrange to coincide with $h_{\gamma}$.

\subsubsection*{Fundamental groups}
When we work with the fundamental group of a space, the product $\ell_1\cdot \ell_2$ of based loops $\ell_1$ and $\ell_2$ first traverses $\ell_1$ and then $\ell_2$.

\section{A polygonal schema of genus two} \label{sec:schema}

\begin{figure}[h]
\begin{tikzpicture}[scale=0.6]
\coordinate (v1) at (90: 3cm and 3cm);
\coordinate (v2) at (45: 3cm and 3cm);
\coordinate (v3) at (0: 3cm and 3cm);
\coordinate (v4) at (315: 3cm and 3cm);
\coordinate (v5) at (270: 3cm and 3cm);
\coordinate (v6) at (225: 3cm and 3cm);
\coordinate (v7) at (180: 3cm and 3cm);
\coordinate (v8) at (135: 3cm and 3cm);
\draw[->-] (v1) -- (v2);
\draw[->-] (v2) -- (v3);
\draw[->-] (v3) -- (v4);
\draw[->-] (v4) -- (v5);
\draw[->-] (v6) -- (v5);
\draw[->-] (v7) -- (v6);
\draw[->-] (v8) -- (v7);
\draw[->-] (v1) -- (v8);
\node at ( 1.5,  2.85) {$a_4$};
\draw (3.2,1.15) node{$a_3$};
\draw (3.25,-1.15) node{$a_2$};
\node at ( 1.4, -3) {$a_1$};
\node at (-1.4, -3) {$a_4$};
\node at (-3.25, -1.15) {$a_3$};
\node at (-3.2,  1.15) {$a_2$};
\node at (-1.5,  2.85) {$a_1$};
\end{tikzpicture}
\caption{The octagon $D$.}
\label{fig:D}
\end{figure}
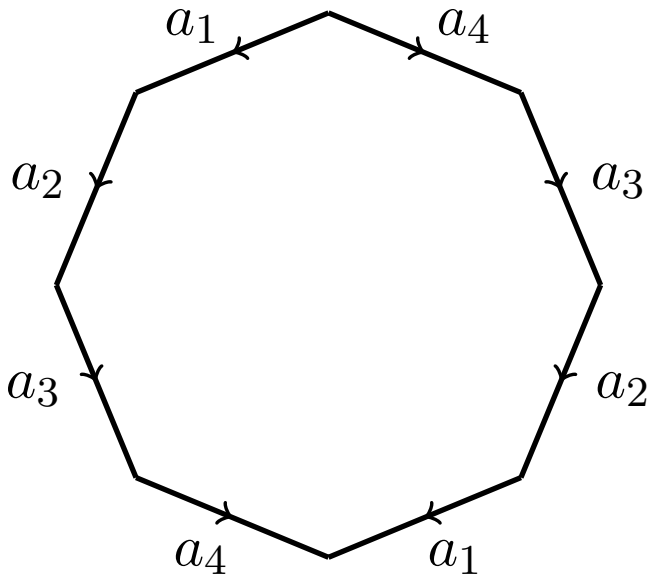

We consider a polygonal schema $D$ shown in Figure~\ref{fig:D}.
This is an octagon, where the edges are labeled 
by letters $a_1, a_2, a_3, a_4$ and each pair of opposite sides of $D$ has the same label. 
The associated surface $\Sigma:=\Sigma_D$ is a closed oriented surface of genus two.
The eight vertices of $D$ are identified with a single point of $\Sigma$, which we take as a basepoint $* \in \Sigma$.
We can think of $a_i$ as a based loop in $\Sigma$.
By abuse of letter, we denote by $a_i$ the corresponding element in the fundamental group $\pi_1(\Sigma)$.
The elements $a_i$ generate $\pi_1(\Sigma)$, and we have the following presentation:
\[
\pi_1(\Sigma) \cong 
\langle a_1, a_2, a_3, a_4 \mid a_1 a_2 a_3 a_4 = a_4 a_3 a_2 a_1 \rangle.
\]

Let us introduce two self-homeomorphisms of $\Sigma$ using its polygonal schema $D$, which were originally considered in \cite{Nak}. 

\begin{figure}[h]
\center

\begin{tikzpicture}[scale=0.6]
\coordinate (v1) at (90: 3cm and 3cm);
\coordinate (v2) at (45: 3cm and 3cm);
\coordinate (v3) at (0: 3cm and 3cm);
\coordinate (v4) at (315: 3cm and 3cm);
\coordinate (v5) at (270: 3cm and 3cm);
\coordinate (v6) at (225: 3cm and 3cm);
\coordinate (v7) at (180: 3cm and 3cm);
\coordinate (v8) at (135: 3cm and 3cm);

\draw[->-] (v1) -- (v2);
\draw[->-] (v2) -- (v3);
\draw[->-] (v3) -- (v4);
\draw[->-] (v4) -- (v5);
\draw[->-] (v6) -- (v5);
\draw[->-] (v7) -- (v6);
\draw[->-] (v8) -- (v7);
\draw[->-] (v1) -- (v8);

\node at ( 1.5,  2.85) {$a_4$};
\node at ( 3.2,  1.15) {$a_3$};
\node at ( 3.25, -1.15) {$a_2$};
\node at ( 1.4, -3) {$a_1$};

\node at (-1.4, -3) {$a_4$};
\node at (-3.25, -1.15) {$a_3$};
\node at (-3.2,  1.15) {$a_2$};
\node at (-1.5,  2.85) {$a_1$};
\node at (90:2.5cm) {$\bullet$};

\draw[->] (4, 0) --(6, 0);
\node at (5, 1) {$\rho$};

\coordinate (v1) at ($(10,0)+(90: 3cm and 3cm)$);
\coordinate (v2) at ($(10,0)+(45: 3cm and 3cm)$);
\coordinate (v3) at ($(10,0)+(0: 3cm and 3cm)$);
\coordinate (v4) at ($(10,0)+(315: 3cm and 3cm)$);
\coordinate (v5) at ($(10,0)+(270: 3cm and 3cm)$);
\coordinate (v6) at ($(10,0)+(225: 3cm and 3cm)$);
\coordinate (v7) at ($(10,0)+(180: 3cm and 3cm)$);
\coordinate (v8) at ($(10,0)+(135: 3cm and 3cm)$);

\draw[->-] (v1) -- (v2);
\draw[->-] (v2) -- (v3);
\draw[->-] (v3) -- (v4);
\draw[->-] (v5) -- (v4);
\draw[->-] (v6) -- (v5);
\draw[->-] (v7) -- (v6);
\draw[->-] (v8) -- (v7);
\draw[->-] (v8) -- (v1);

\node at (11.5,  2.85) {$a_3$};
\node at (13.2,  1.15) {$a_2$};
\node at (13.25, -1.15) {$a_1$};
\node at (11.4, -3) {$a_4$};

\node at (8.6, -3) {$a_3$};
\node at (6.75, -1.15) {$a_2$};
\node at (6.8,  1.15) {$a_1$};
\node at (8.5,  2.85) {$a_4$};
\node at ($(10,0)+(135:2.5cm)$) {$\bullet$};
\end{tikzpicture}

\caption{The self-homeomorphism $\rho$.}
\label{fig:rho}
\end{figure}
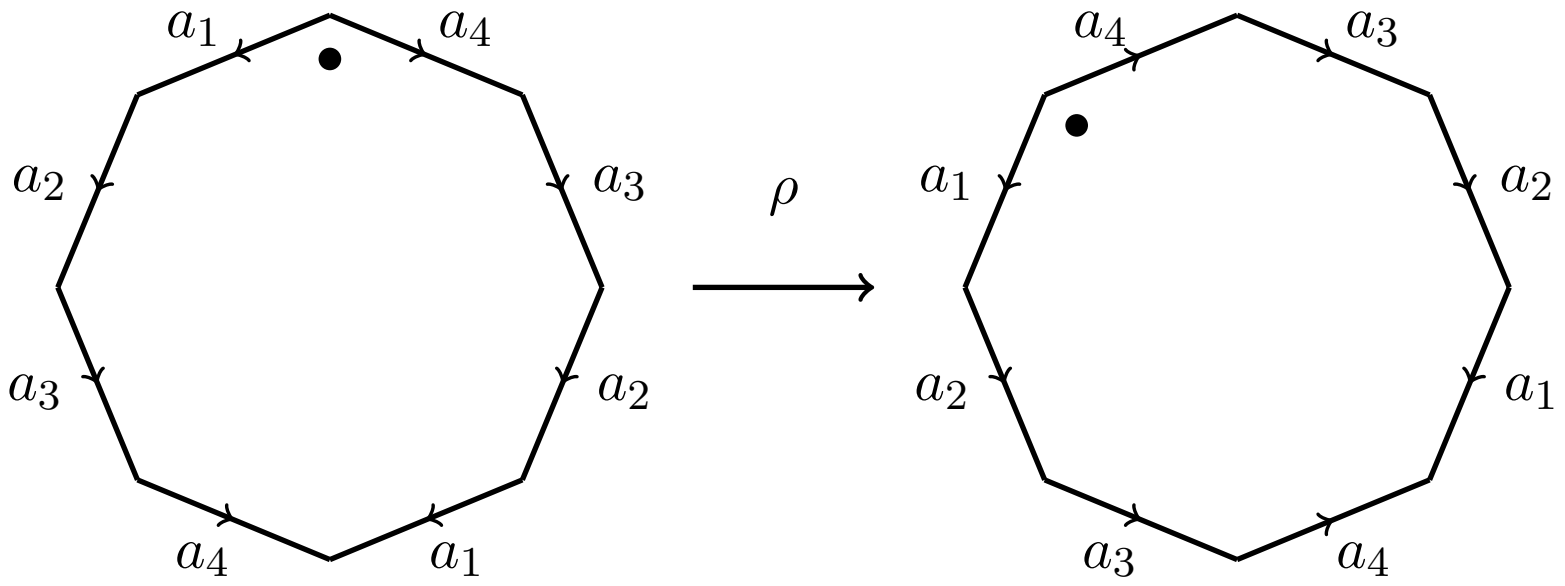

\begin{dfn} \label{dfn:ro} 
We consider the operation of rotating $D$ by $\pi/4$ counterclockwise as shown in Figure~\ref{fig:rho}. 
Let $\rho$ be the self-homeomorphism of $\Sigma$ induced by this operation.
In more detail, the parallel translation gives a combinatorial equivalence from the final schema to the initial schema in Figure~\ref{fig:rho}.
Post-composing this combinatorial equivalence with the $\pi/4$-rotation, we obtain the desired $\rho$. 
\end{dfn}

\begin{figure}[h]
\center

\begin{tikzpicture}[scale=0.6]
\coordinate (v1) at (90: 3cm and 3cm);
\coordinate (v2) at (45: 3cm and 3cm);
\coordinate (v3) at (0: 3cm and 3cm);
\coordinate (v4) at (315: 3cm and 3cm);
\coordinate (v5) at (270: 3cm and 3cm);
\coordinate (v6) at (225: 3cm and 3cm);
\coordinate (v7) at (180: 3cm and 3cm);
\coordinate (v8) at (135: 3cm and 3cm);

\draw[->-] (v1) -- (v2);
\draw[->-] (v2) -- (v3);
\draw[->-] (v3) -- (v4);
\draw[->-] (v4) -- (v5);
\draw[->-] (v6) -- (v5);
\draw[->-] (v7) -- (v6);
\draw[->-] (v8) -- (v7);
\draw[->-] (v1) -- (v8);
\draw[dotted, ->-] (v3) -- (v7);

\node at ( 1.5,  2.85) {$a_4$};
\node at ( 3.2,  1.15) {$a_3$};
\node at ( 3.25, -1.15) {$a_2$};
\node at ( 1.4, -3) {$a_1$};

\node at (-1.4, -3) {$a_4$};
\node at (-3.25, -1.15) {$a_3$};
\node at (-3.2,  1.15) {$a_2$};
\node at (-1.5,  2.85) {$a_1$};

\node at (0, 0.5) {$b_2$};

\node at (0, 1.7) {$A$};
\node at (0, -1.3) {$B$}; 

\draw[->] (3.5, 0) --(6.5, 0);
\node at (5, 0.5) {$\delta$};

\coordinate (v1) at ($(10,0)+(90: 3cm and 3cm)$);
\coordinate (v2) at ($(10,0)+(45: 3cm and 3cm)$);
\coordinate (v3) at ($(10,0)+(0: 3cm and 3cm)$);
\coordinate (v4) at ($(10,0)+(315: 3cm and 3cm)$);
\coordinate (v5) at ($(10,0)+(270: 3cm and 3cm)$);
\coordinate (v6) at ($(10,0)+(225: 3cm and 3cm)$);
\coordinate (v7) at ($(10,0)+(180: 3cm and 3cm)$);
\coordinate (v8) at ($(10,0)+(135: 3cm and 3cm)$);

\draw[->-] (v1) -- (v2);
\draw[->-] (v2) -- (v3);
\draw[->-] (v3) -- (v4);
\draw[->-] (v5) -- (v4);
\draw[->-] (v6) -- (v5);
\draw[->-] (v7) -- (v6);
\draw[->-] (v8) -- (v7);
\draw[->-] (v8) -- (v1);
\draw[dotted, ->-] (v7) -- (v3);

\node at (11.5,  2.85) {$a_3$};
\node at (13.2,  1.15) {$b_2$};
\node at (13.25, -1.15) {$a_1$};
\node at (11.4, -3) {$a_4$};

\node at (8.6, -3) {$a_3$};
\node at (6.75, -1.15) {$b_2$};
\node at (6.8, 1.15) {$a_1$};
\node at (8.5, 2.95) {$a_4$};

\node at (10, 0.5) {$a_2$};

\node at (10, 1.5) {$A$};
\node at (10, -1.5) {$B$}; 

\draw[->] (0, 3.5) --(0, 5.5);
\node at (-0.5, 4.5) {(1)};
\coordinate (v1) at ($(0,14.5)+(90: 2.5cm and 2.5cm)$);
\coordinate (v2) at ($(0,14.5)+(18: 2.5cm and 2.5cm)$);
\coordinate (v31) at ($(0,14.5)+(162: 2.5cm and 2.5cm)$);
\coordinate (v71) at ($(0,14.5)+(234: 2.5cm and 2.5cm)$);
\coordinate (v8) at ($(0,14.5)+(306: 2.5cm and 2.5cm)$);
\node at (90:16.5cm) {$\bullet$};
\coordinate (v32) at ($(0,8.5)+(54: 2.5cm and 2.5cm)$);
\coordinate (v4) at ($(0,8.5)+(342: 2.5cm and 2.5cm)$);
\coordinate (v5) at ($(0,8.5)+(270: 2.5cm and 2.5cm)$);
\coordinate (v6) at ($(0,8.5)+(198: 2.5cm and 2.5cm)$);
\coordinate (v72) at ($(0,8.5)+(126: 2.5cm and 2.5cm)$);
\node at (90:6.5cm) {$\bullet$};

\node at (0, 14.5) {$A$};
\node at (0, 8.5) {$B$};

\draw[->-] (v1) -- (v2);
\draw[->-] (v1) -- (v31);
\draw[->-] (v31) -- (v71);
\draw[->-] (v8) -- (v71);
\draw[->-] (v2) -- (v8);

\draw[->-] (v32) -- (v4);
\draw[->-] (v4) -- (v5);
\draw[->-] (v6) -- (v5);
\draw[->-] (v72) -- (v6);
\draw[->-] (v32) -- (v72);

\node at (-1.7, 6.5) {$a_4$};
\node at (-2.63, 9.3) {$a_3$};
\node at (2.63, 9.3) {$a_2$};
\node at (1.7, 6.5) {$a_1$};
\node at (0.2, 11) {$b_2$};

\node at (1.65, 16.5) {$a_4$};
\node at (2.65, 13.8) {$a_3$};
\node at (-2.65,  13.8) {$a_2$};
\node at (-1.6,  16.5) {$a_1$};
\node at ( 0.2, 12) {$b_2$};

\draw[->] (3.5, 11.5) --(6.5, 11.5);
\node at (5, 12) {(2)};

\coordinate (v1) at ($(10,14.5)+(90: 2.5cm and 2.5cm)$);
\coordinate (v2) at ($(10,14.5)+(18: 2.5cm and 2.5cm)$);
\coordinate (v31) at ($(10,14.5)+(162: 2.5cm and 2.5cm)$);
\coordinate (v71) at ($(10,14.5)+(234: 2.5cm and 2.5cm)$);
\coordinate (v8) at ($(10,14.5)+(306: 2.5cm and 2.5cm)$);
\node at ($(10,14.5)+(162:2cm)$) {$\bullet$};

\coordinate (v32) at ($(10,8.5)+(54: 2.5cm and 2.5cm)$);
\coordinate (v4) at ($(10,8.5)+(342: 2.5cm and 2.5cm)$);
\coordinate (v5) at ($(10,8.5)+(270: 2.5cm and 2.5cm)$);
\coordinate (v6) at ($(10,8.5)+(198: 2.5cm and 2.5cm)$);
\coordinate (v72) at ($(10,8.5)+(126: 2.5cm and 2.5cm)$);

\node at ($(10,8.5)+(342: 2cm)$) {$\bullet$};

\node at (10, 14.5) {$A$};
\node at (10, 8.5) {$B$};

\draw[->-] (v1) -- (v2);
\draw[->-] (v31) -- (v1);
\draw[->-] (v31) -- (v71);
\draw[->-] (v71) -- (v8);
\draw[->-] (v2) -- (v8);

\draw[->-] (v32) -- (v4);
\draw[->-] (v5) -- (v4);
\draw[->-] (v6) -- (v5);
\draw[->-] (v72) -- (v6);
\draw[->-] (v72) -- (v32);

\node at (11.65, 16.5) {$a_3$};
\node at (12.65, 13.8) {$b_2$};
\node at (7.35,  13.8) {$a_1$};
\node at (8.35,  16.5) {$a_4$};
\node at (10.2, 12) {$a_2$};

\node at (8.3, 6.5) {$a_3$};
\node at (7.37, 9.3) {$b_2$};
\node at (12.63, 9.3) {$a_1$};
\node at (11.7, 6.5) {$a_4$};
\node at (10.2, 11) {$a_2$};

\draw[->] (10, 5.5) --(10, 3.5);
\node at (10.5,4.5 ) {(3)};
\end{tikzpicture}

\caption{The self-homeomorphism $\delta$.}
\label{fig:delta}
\end{figure}
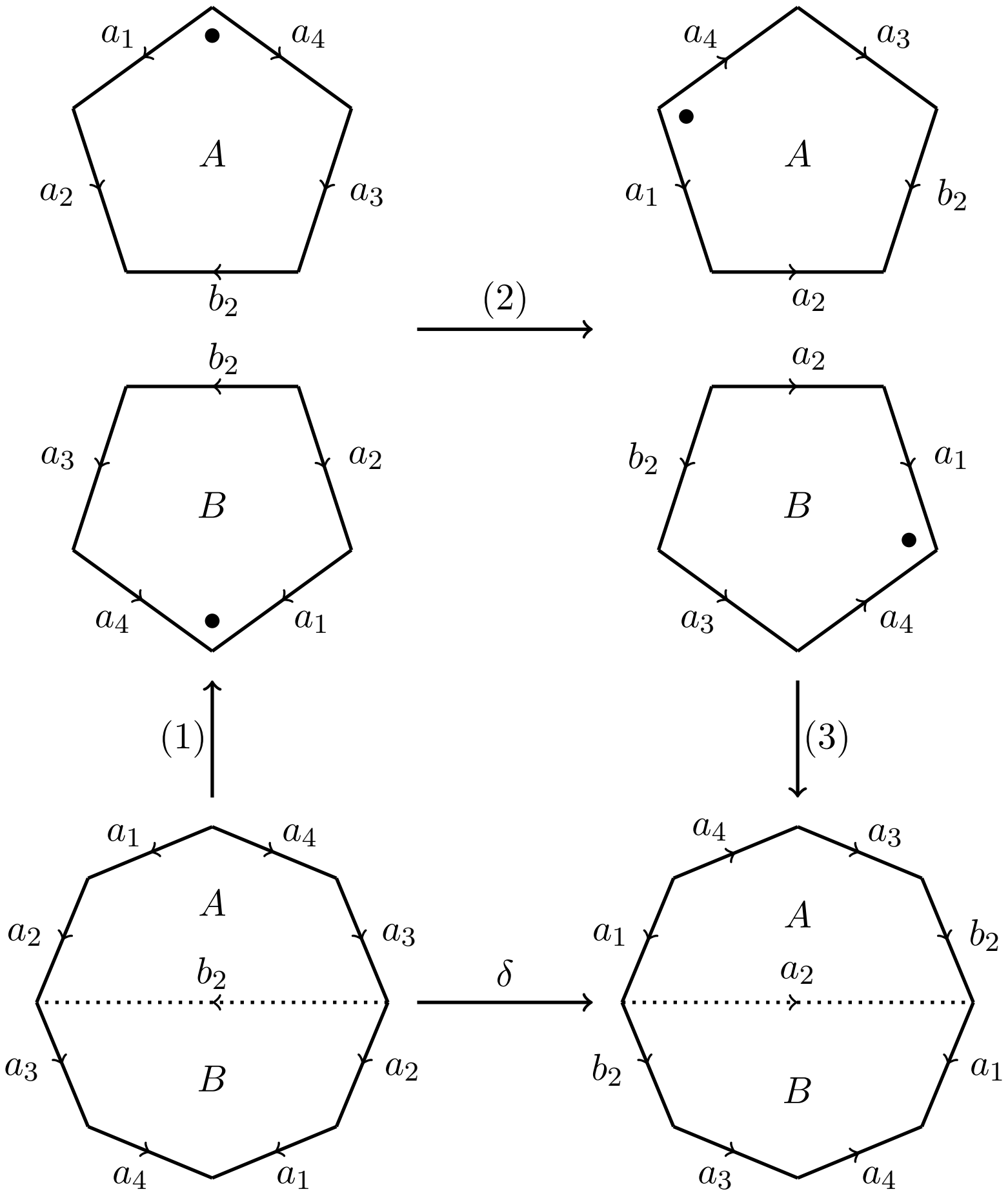

\begin{dfn} \label{dfn:delta} 
We consider the following operation for $\Sigma$ as shown in Figure~\ref{fig:delta}. 
Let $b_2$ be the horizontal diagonal of $D$ as shown in the bottom left of Figure~\ref{fig:delta}, and let $A$ and $B$ be the sub-regions of $D$ above and below $b_2$, respectively.
\begin{enumerate}
    \item [(1)] First we cut $D$ along $b_2$ into two pieces $A$ and $B$ and regard them as pentagons; 
    \item[(2)] next we rotate $A$ and $B$ counterclockwise by $2\pi/5$, respectively;
    \item[(3)] then we paste $A$ and $B$ along $a_2$, and we regard it as an octagon. 
\end{enumerate}
After the step (3), we obtain a polygonal schema combinatorially equivalent to $D$.
Let $\delta$ be the self-homeomorphism of $\Sigma$ induced by composition of these three steps.
Here, we post-compose a combinatorial equivalence from the final schema to the initial one in the same way as in Definition~\ref{dfn:ro}. 
\end{dfn}

Let $\M$ be the mapping class group of $\Sigma$. 
We consider $\rho$ and $\delta$ as elements in $\M$.
Since $\rho$ and $\delta$ preserve the basepoint of $\Sigma$, we can also consider them as elements in the mapping class group $\Mp$ of the marked surface $(\Sigma,*)$.
Regarded as elements in $\Mp$, their Dehn-Nielsen action on $\pi_1(\Sigma)$ is given as follows:
\[
\rho \colon  
\begin{cases}
a_1 \mapsto a_2 \\
a_2 \mapsto a_3 \\
a_3 \mapsto a_4 \\
a_4 \mapsto a_1^{-1}
\end{cases}
\qquad
\delta \colon 
\begin{cases}
a_1 \mapsto a_2 \\
a_2 \mapsto a_3a_4a_1^{-1}a_2^{-1} \ (= a_2^{-1}a_1^{-1}a_4a_3) \\
a_3 \mapsto a_4 \\
a_4 \mapsto a_1^{-1}
\end{cases}
\] 

The element $\rho^4$ is a hyperelliptic involution of $\Sigma$, and it acts on $\pi_1(\Sigma)$ by $a_i \mapsto a_i^{-1}$.

\begin{rem} \label{rem:rd_all}
Temporarily, we say that a diagonal of $D$ is big if it is of the form $\rho^i(b_2)$ for some $i \in \{0,1,2,3\}$. 
Cutting $D$ along a big diagonal and glue the resulting two pieces along any pair of edges of $D$, we obtain a polygonal schema combinatorially equivalent to the initial schema $D$. 
Using the same argument as \cite[Proposition~6.6]{Nak}, one can verify that the mapping classes in $\M$ induced from such cut-and-paste operations can be expressed as words in $\rho$ and $\delta$. 
Meanwhile, any cut-and-paste operations starting with a non-big diagonal of $D$ yields a polygonal schema not combinatorially equivalent to $D$. 
Thus, the group generated by all possible cut-and-paste and rotation operations to $D$ is generated by $\rho$ and $\delta$.
\end{rem}

\section{Relations among generators} \label{sec:rel}
We show several relations satisfied by $\rho$ and $\delta$.
Recall that there is a natural homomorphism $\mathcal{F}\colon \Mp \to \M$ called the forgetful map \cite[Section~4.2]{FM}.

\begin{prop} \label{prop:ro-rel}
The following relations hold in $\Mp$ (hence also in $\M$).
\begin{enumerate}
\item[(RC1)] $\rho^8 = 1$.
\item[(RC2)] $\delta^5 = 1$.
\item[(RC3)] $\rho^4 \delta = \delta \rho^4$.
\item[(RC4)] $\delta^2 \rho \delta^2 \rho \delta^2 = \rho \delta \rho$.
\end{enumerate}
\end{prop}

\begin{proof} 
The first three relations are topologically clear.
The relations (RC1) and (RC2) follow from the fact that $\rho$ is induced from the $(\pi/4)$-rotation of $D$ and $\delta$ from the $(2\pi/5)$-rotation of the two pieces $A$ and $B$.
For (RC3), the $\pi$-rotation of $D$ commutes with the operation in Figure~\ref{fig:delta}, and this descends to the commutativity of $\rho^4$ and $\delta$. 

To prove (RC4), we make use of the Dehn-Nielsen action of $\Mp$ on $\pi_1(\Sigma)$, which is faithful (see e.g., \cite[Chapter~8]{FM}). 
It is sufficient to check that the both sides of each formula act in the same way on the generators of $\pi_1(\Sigma)$.
For this purpose, we use the formulas for the action of $\rho$ and $\delta$ given in the last section.
For computational convenience, we show $(\rho\delta^2)^3=\rho^2\delta\rho$, a relation equivalent to (RC4). 
For $\rho\delta^2$, we compute
\begin{align*}
\rho\delta^2(a_1)
&=\rho\delta(a_2)=\rho(a_3a_4a_1^{-1}a_2^{-1})=a_4a_1^{-1}a_2^{-1}a_3^{-1}, \\
\rho\delta^2(a_2) 
&=\rho\delta(a_3a_4a_1^{-1}a_2^{-1})=\rho(a_4a_1^{-1}a_2^{-1}a_2a_1a_4^{-1}a_3^{-1}) \\
&=\rho(a_3^{-1})=a_4^{-1}, \\
\rho\delta^2(a_3)&=\rho\delta(a_4)=\rho(a_1^{-1})=a_2^{-1}, \\
\rho\delta^2(a_4)&=\rho\delta(a_1^{-1})=\rho(a_2^{-1})=a_3^{-1}. 
\end{align*}
Hence, we have 
\begin{align*}
(\rho\delta^2)^3(a_1)
&=(\rho\delta^2)^2(a_4a_1^{-1}a_2^{-1}a_3^{-1})
=\rho\delta^2(a_3^{-1}a_3a_2a_1a_4^{-1}a_4a_2) \\
&=\rho\delta^2(a_2a_1a_2)=a_4^{-1}a_4a_1^{-1}a_2^{-1}a_3^{-1}a_4^{-1}
=a_1^{-1}a_2^{-1}a_3^{-1}a_4^{-1}, \\
(\rho\delta^2)^3(a_2)
&=(\rho\delta^2)^2(a_4^{-1})=\rho\delta^2(a_3)=a_2^{-1}, \\
(\rho\delta^2)^3(a_3)
&=(\rho\delta^2)^2(a_2^{-1})=\rho\delta^2(a_4)=a_3^{-1}, \\
(\rho\delta^2)^3(a_4)
&=(\rho\delta^2)^2(a_3^{-1})=\rho\delta^2(a_2)=a_4^{-1}. 
\end{align*}
For $\rho^2\delta\rho$, we compute 
\begin{align*}
\rho^2\delta\rho(a_1)&=\rho^2\delta(a_2)=\rho^2(a_3a_4a_1^{-1}a_2^{-1})=a_1^{-1}a_2^{-1}a_3^{-1}a_4^{-1}, \\
\rho^2\delta\rho(a_2)&=\rho^2\delta(a_3)=\rho^2(a_4)=a_2^{-1}, \\
\rho^2\delta\rho(a_3)&=\rho^2\delta(a_4)=\rho^2(a_1^{-1})=a_3^{-1}, \\
\rho^2\delta\rho(a_4)&=\rho^2\delta(a_1^{-1})=\rho^2(a_2^{-1})=a_4^{-1}. 
\end{align*}
This completes the proof of $(\rho \delta^2)^3 = \rho^2 \delta \rho$.
\end{proof}

\begin{rem} 
The relation (RC4) was essentially found in \cite{Nak}.
In fact, under the relations (RC1), (RC2) and (RC3), the relation (RC4) is obtained from the relation (6.5) in \cite[Proposition~6.5]{Nak} by the substitution $\omega_2 = \rho^{-1} \delta^3$.
In the setting of \cite{Nak}, cut-and-paste mapping classes and rotational symmetries are considered in the quotient of $\M$ by the group generated by the hyperelliptic involution $\rho^4$, and hence the relations (RC1) and (RC3) hold trivially. 
In $\M$, the relation (RC3) also follows from the fact that the hyperelliptic involution is central.
\end{rem}

\section{The odd spin mapping class group} \label{sec:spin}

In this section, we view $\rho$ and $\delta$ as elements of $\M$.

\begin{dfn}
Let $\RC$ be the subgroup of $\M$ generated by $\rho$ and $\delta$. 
\end{dfn}

Our choice of the symbol for this group indicates that it comes from `Rotation' and `Cut-and-paste' operations. 
We show that the polygonal schema $D$ determines an odd spin structure on $\Sigma$ and that $\RC$ coincides with the associated spin mapping class group. 

To begin with, we recall generalities on spin structures on surfaces.
Spin structures on a closed oriented surface $S$ correspond to quadratic forms on the first homology group of $S$ with $\Z_2$-coefficients (see e.g., \cite{Joh}).
That is, a spin structure $q$ on $S$ can be regarded as a map 
\[
q \colon H_1(S ; \mathbb{Z}_2) \to \mathbb{Z}_2
\]
such that $q(x + y) = q(x) + q(y) + (x \cdot y)$ for any $x,y \in H_1(S ; \mathbb{Z}_2)$.
Here, $(x \cdot y)$ is the $\mathbb{Z}_2$-intersection form.
If $q$ is a spin structure on $S$ and $f$ is a self-homeomorphism of $S$, then the composition $q \circ f_*$ is again a spin structure on $S$, where $f_*$ is the automorphism of $H_1(S; \Z_2)$ induced by $f$.
In this way, the mapping class group of $S$ acts on the set of spin structures on $S$.
The stabilizer at $q$ of this action is called the spin mapping class group with respect to $q$.
The Arf invariant of $q$ is defined to be $\mathrm{Arf}(q):= \sum_i q(a_i)q(b_i) \in \Z_2$, where $\{ a_i, b_i\}_i$ is a symplectic basis of $H_1(S;\mathbb{Z}_2)$.
Note that $\mathrm{Arf}(q)$ is independent of the choice of a symplectic basis. 
The spin structure $q$ is called odd (resp. even) if $\mathrm{Arf}(q) = 1$ (resp. $\mathrm{Arf}(q) = 0$).

Now, consider our surface $\Sigma$ of genus two.
The polygonal schema $D$ defines a spin structure $q_D$ on $\Sigma$ as follows.
The homology classes $x_i:=[a_i]$ ($i=1,2,3,4$) of the generators of $\pi_1(\Sigma)$ constitute a $\Z_2$-basis of $H_1(\Sigma; \mathbb{Z}_2)$.
Note, however, that it is not a symplectic basis; we have $(x_i\cdot x_j) = 1$ for any $1 \le i \neq j \le 4$. 
We set $q_D(x_i):= 0$ for all $i=1,2,3,4$ and extend it to a quadratic form on $H_1(\Sigma;\Z_2)$, which we denote by the same letter $q_D$.

\begin{lem} \label{lem:q}
The quadratic form $q_D$ is preserved by the action of $\RC$.
\end{lem}

\begin{proof}
The action of generators of $\RC$ on $H_1(\Sigma ; \mathbb{Z}_2)$ is given as follows: 
\[
\rho \colon
\begin{cases}
x_1 \mapsto x_2 \\ 
x_2 \mapsto x_3 \\
x_3 \mapsto x_4 \\
x_4 \mapsto x_1
\end{cases} 
\qquad
\delta \colon
\begin{cases}
x_1 \mapsto x_2 \\ 
x_2 \mapsto x_1 + x_2 + x_3 + x_4 \\ 
x_3 \mapsto x_4 \\
x_4 \mapsto x_1
\end{cases}
\]
Using these formulas, we check the equations $q_D (\rho (x_i)) = q_D (x_i)$ and $q_D (\delta (x_i)) = q_D (x_i)$ 
for $1 \leq i \leq 4$. 
Since $\rho$ permutes the basis elements $x_i$ and $q_D$ sends them to zero, the first equations for $\rho$ clearly hold.

The equations for $\delta$ are proved as follows:
For $i=1,3,4$, clearly
\[
q_D (\delta (x_i)) = 0 = q_D (x_i).
\]
For $i = 2$, we compute 
\[
q_D (\delta (x_2))
 = q_D \Big( \sum_{i=1}^4 x_i \Big)
 = \sum_{i=1}^4 q_D (x_i) + \sum_{1 \leq i < j \leq 4} (x_i \cdot x_j) 
 = 0 
 = q_D (x_2).
\]
This completes the proof.
\end{proof}

\begin{rem}
The spin structure $q_D$ is characterized as the unique spin structure on $\Sigma$ preserved by $\RC$. 
For, if a spin structure $q$ is preserved by $\rho$, then $q(x_i)$ has to be independent of $i$.
If $q$ is also preserved by $\delta$, then the condition $q(\delta(x_2)) = q(x_2)$ implies $q(x_2) = 0$, thus $q = q_D$.
\end{rem}

The spin structure $q_D$ is odd.
One can check this directly, for instance, using a symplectic basis $\{ x_1 + x_3 + x_4, x_2 + x_3 + x_4, x_3, x_4 \}$.

Let $\M[q_D]$ be the spin mapping class group with respect to $q_D$.
As there are $6$ odd spin structures on $\Sigma$ and $\M$ acts on the set of odd spin structures on $\Sigma$ transitively, the index of $\M[q_D]$ in $\M$ is 6.
Lemma~\ref{lem:q} implies that $\RC$ is a subgroup of $\M[q_D]$.
We will show the following:

\begin{thm} \label{thm:RC=M[q]}
$\RC = \M[q_D]$.
\end{thm}

\begin{figure}[h]
\[
\begin{tikzpicture}[scale=0.6]
\coordinate (v1) at (90: 3cm and 3cm);
\coordinate (v2) at (45: 3cm and 3cm);
\coordinate (v3) at (0: 3cm and 3cm);
\coordinate (v4) at (315: 3cm and 3cm);
\coordinate (v5) at (270: 3cm and 3cm);
\coordinate (v6) at (225: 3cm and 3cm);
\coordinate (v7) at (180: 3cm and 3cm);
\coordinate (v8) at (135: 3cm and 3cm);

 \tikzset{arrow/.style={ postaction={decorate,decoration={markings,mark=at position 0.8 with {\arrow{>}}}}}}
\draw[arrow] (v1) -- (v2);
\draw[arrow] (v2) -- (v3);
\draw[arrow] (v3) -- (v4);
\draw[arrow] (v4) -- (v5);
\draw[arrow] (v6) -- (v5);
\draw[arrow] (v7) -- (v6);
\draw[arrow] (v8) -- (v7);
\draw[arrow] (v1) -- (v8);

\node at ( 1.5,  2.85) {$a_4$};
\node at ( 3.2,  1.15) {$a_3$};
\node at ( 3.25, -1.15) {$a_2$};
\node at ( 1.4, -3) {$a_1$};

\node at (-1.4, -3) {$a_4$};
\node at (-3.25, -1.15) {$a_3$};
\node at (-3.2,  1.15) {$a_2$};
\node at (-1.5,  2.85) {$a_1$};

\coordinate (vm1) at (67.5: 2.77cm);
\coordinate (vm2) at (22.5: 2.77cm);
\coordinate (vm3) at (337.5: 2.77cm);
\coordinate (vm4) at (292.5: 2.77cm);
\coordinate (vm5) at (247.5: 2.77cm);
\coordinate (vm6) at (202.5: 2.77cm);
\coordinate (vm7) at (157.5: 2.77cm);
\coordinate (vm8) at (112.5: 2.77cm);
\fill (0,0) circle[radius=3pt] node[left]{$p_0$};
\fill (v1) circle[radius=3pt] node[above=2pt]{$p_5$};
\fill (v2) circle[radius=3pt];
\fill (v3) circle[radius=3pt];
\fill (v4) circle[radius=3pt];
\fill (v5) circle[radius=3pt];
\fill (v6) circle[radius=3pt];
\fill (v7) circle[radius=3pt];
\fill (v8) circle[radius=3pt];
\fill (vm1) circle[radius=3pt] node[below=2pt]{$p_4$};
\fill (vm2) circle[radius=3pt] node[left]{$p_3$};
\fill (vm3) circle[radius=3pt] node[left]{$p_2$};
\fill (vm4) circle[radius=3pt] node[above=2pt]{$p_1$};
\fill (vm5) circle[radius=3pt];
\fill (vm6) circle[radius=3pt];
\fill (vm7) circle[radius=3pt];
\fill (vm8) circle[radius=3pt];
\end{tikzpicture} 
\hspace{3em}
\begin{tikzpicture}[scale=0.6]
\coordinate (v1) at (90: 3cm and 3cm);
\coordinate (v2) at (45: 3cm and 3cm);
\coordinate (v3) at (0: 3cm and 3cm);
\coordinate (v4) at (315: 3cm and 3cm);
\coordinate (v5) at (270: 3cm and 3cm);
\coordinate (v6) at (225: 3cm and 3cm);
\coordinate (v7) at (180: 3cm and 3cm);
\coordinate (v8) at (135: 3cm and 3cm);

 \tikzset{arrow/.style={ postaction={decorate,decoration={markings,mark=at position 0.8 with {\arrow{>}}}}}}
\draw[arrow] (v1) -- (v2);
\draw[arrow] (v2) -- (v3);
\draw[arrow] (v3) -- (v4);
\draw[arrow] (v4) -- (v5);
\draw[arrow] (v6) -- (v5);
\draw[arrow] (v7) -- (v6);
\draw[arrow] (v8) -- (v7);
\draw[arrow] (v1) -- (v8);

\node at ( 1.5,  2.85) {$a_4$};
\node at ( 3.2,  1.15) {$a_3$};
\node at ( 3.25, -1.15) {$a_2$};
\node at ( 1.4, -3) {$a_1$};

\node at (-1.4, -3) {$a_4$};
\node at (-3.25, -1.15) {$a_3$};
\node at (-3.2,  1.15) {$a_2$};
\node at (-1.5,  2.85) {$a_1$};

\coordinate (vm1) at (67.5: 2.77cm);
\coordinate (vm2) at (22.5: 2.77cm);
\coordinate (vm3) at (337.5: 2.77cm);
\coordinate (vm4) at (292.5: 2.77cm);
\coordinate (vm5) at (247.5: 2.77cm);
\coordinate (vm6) at (202.5: 2.77cm);
\coordinate (vm7) at (157.5: 2.77cm);
\coordinate (vm8) at (112.5: 2.77cm);

\draw (vm1) to[out=-90,in=-180] (vm2);
\draw (vm2) to[out=-135,in=-225] (vm3);
\draw (vm3) to[out=-180,in=-270] (vm4);

\draw (vm5) to[out=-270,in=0] (vm6);
\draw (vm6) to[out=-315,in=-45] (vm7);
\draw (vm7) to[out=0,in=-90] (vm8);

\draw (vm8) -- (vm4);

\node at (1, 1.3) {$C_4$};
\node at (1.6, 0) {$C_3$};
\node at (1.2, -1.05) {$C_2$};
\node at (-0.5, 0) {$C_1$};
\fill (0,0) circle[radius=3pt];
\fill (v1) circle[radius=3pt];
\fill (v2) circle[radius=3pt];
\fill (v3) circle[radius=3pt];
\fill (v4) circle[radius=3pt];
\fill (v5) circle[radius=3pt];
\fill (v6) circle[radius=3pt];
\fill (v7) circle[radius=3pt];
\fill (v8) circle[radius=3pt];
\fill (vm1) circle[radius=3pt];
\fill (vm2) circle[radius=3pt];
\fill (vm3) circle[radius=3pt];
\fill (vm4) circle[radius=3pt];
\fill (vm5) circle[radius=3pt];
\fill (vm6) circle[radius=3pt];
\fill (vm7) circle[radius=3pt];
\fill (vm8) circle[radius=3pt];
\end{tikzpicture}
\]
\caption{The simple closed curves $C_1$, $C_2$, $C_3$ and $C_4$.}
\label{fig:SCC}
\end{figure}
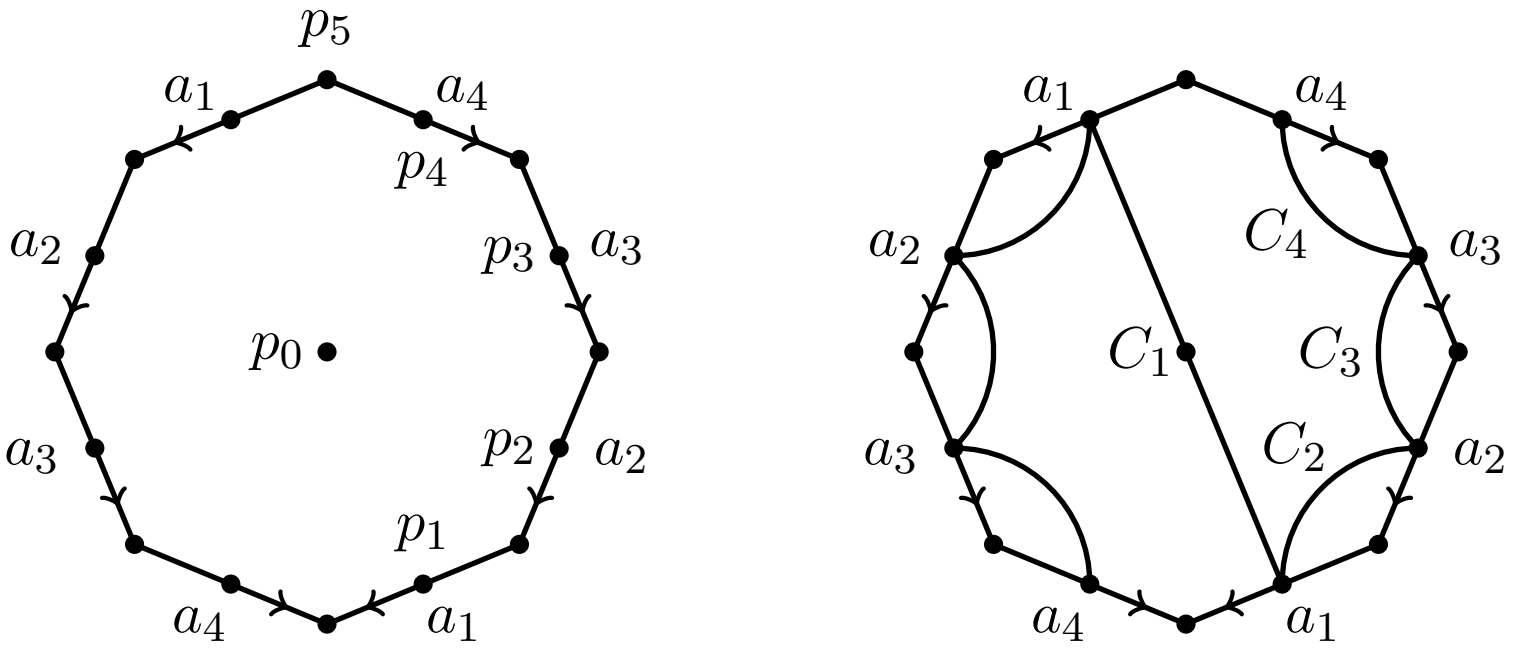

We state preliminaries to the proof of the theorem.
Let $\Sigma \to S^2$ be the 2-sheeted branched covering determined by the hyperelliptic involution
\[
\iota := \rho^4.
\]
The fixed points of $\iota$ are $p_0, p_1, \ldots, p_4, p_5 = * \in \Sigma$, where $p_0$ is the center of $D$ and $p_i$ is the midpoint of $a_i$ for $i \in \{ 1,2,3,4\}$.
See Figure~\ref{fig:SCC}.
Let $\overline{p}_i \in S^2$ be the image of $p_i$.

By the Birman-Hilden theorem (\cite{BH73}), we have a short exact sequence
\[
1 \to \langle \iota \rangle \to \M \overset{\pi}{\to} \Mz \to 1.
\]
Here, $\Mz$ is the mapping class group of the marked 2-sphere $(S^2, \{ \overline{p_i} \}_{i=0}^5)$. 
Let $\Mz^*$ be the stabilizer at $\overline{p}_5$ of the natural action of the group $\Mz$ on the set of marked points $\{ \overline{p_i} \}_{i=0}^5$. 

\begin{prop} \label{prop:MzRC}
$\pi^{-1}(\Mz^*) \subset \RC$.
\end{prop}

Theorem~\ref{thm:RC=M[q]} follows from Proposition~\ref{prop:MzRC}, since we have the following sequence of inclusions
\[
\pi^{-1}(\Mz^*) \subset \RC \subset \M[q_D] \subset \M
\]
and both $\pi^{-1}(\Mz^*)$ and $\M[q_D]$ are of index $6$ in $\M$.

\begin{rem}
Spin structures on a hyperelliptic Riemann surface correspond to subsets of its Weierstrass points with suitable cardinality.
See \cite[IIIa, \S6]{Mum}.
This correspondence is equivariant under the action of the hyperelliptic mapping class group.
In our topological setting of genus two, the odd spin structures on $\Sigma$ correspond to one-point subsets of $\{ p_i\}_{i=0}^5$. 
One can verify that the spin structure $q_D$ corresponds to $\{ p_5\}$. 
The equality $\pi^{-1}(\Mz^*) = \M[q_D]$ also follows from this fact.
\end{rem}

To prove Proposition~\ref{prop:MzRC}, we need some setup. 
Let $C_1$, $C_2$, $C_3$ and $C_4$ be $\iota$-invariant simple closed curves on $\Sigma$ as depicted in Figure~\ref{fig:SCC}.
Let $\gamma_i \subset S^2$ be the image of $C_i$ by the branched covering map $\Sigma \to S^2$.
This is a simple arc connecting $\overline{p}_{i-1}$ and $\overline{p}_{i}$. 
We denote by $\sigma_i$ the half twist along $\gamma_i$, which is an element of $\Mz^*$, and $t_i$ the right handed Dehn twist along $C_i$, which is an element of $\M$.
We have $\pi(t_i) = \sigma_i$.
Let $N$ be a small closed disk neighborhood of $\overline{p}_5$. 
Then, the mapping class group of the punctured disk $(S^2 \setminus {\rm Int} N, \{ \overline{p}_i \}_{i=0}^4)$ is isomorphic to Artin's braid group $B_5$.
(Here, punctures may be permuted.)
We can regard $\sigma_i$'s as elements in $B_5$. 
By extending self-homeomorphisms of
the punctured disk $(S^2 \setminus {\rm Int} N, \{ \overline{p}_i \}_{i=0}^4)$ by the identity map of $N$, we have a homomorphism $\mathcal{E}\colon B_5 \to \Mz^*$ which fits into the following short exact sequence:
\[
1 \to \Z \to B_5 \overset{\mathcal{E}}{\to} \Mz^* \to 1.
\]
Here, the generator $1 \in \Z$ is sent to the central element $\zeta = (\sigma_1 \sigma_2 \sigma_3 \sigma_4)^5$.
See \cite[Lemma~2.2]{BB01}. 
By the braid relation among the Dehn twists $t_i$, the homomorphism $\mathcal{E}$ lifts to a homomorphism $\widetilde{\mathcal{E}}\colon B_5 \to \pi^{-1}(\Mz^*)$ sending $\sigma_i$ to $t_i$.
The $\widetilde{\mathcal{E}}$-image of $\zeta$ is non-trivial and hence must be equal to the hyperelliptic involution: we have $\iota = (t_1t_2t_3t_4)^5$.
What is more, $\iota$ is central in $\M$.
Therefore $\widetilde{\mathcal{E}}$ is surjective, and the kernel is generated by the square of $\zeta$. 
As a summary, we have 

\begin{lem} \label{lem:gen-ti}
The group $\pi^{-1}(\Mz^*)$ is generated by $t_1$, $t_2$, $t_3$ and $t_4$.
Furthermore, we have the group isomorphism $\pi^{-1}(\Mz^*) \cong B_5/ \langle (\sigma_1 \sigma_2 \sigma_3 \sigma_4)^{10} \rangle$ under which $t_i$ corresponds to $\sigma_i$.
\end{lem}

We need one more lemma.

\begin{lem} \label{lem:t_i=ro}
In $\Mp$ (and hence in $\M$ as well), we have
\begin{align*}
t_1 &= \rho^3 \delta^{-1} \rho^{-2}, \\
t_2 &= \rho^{-2} \delta \rho \delta^{-2} \rho^2, \\
t_3 &= \rho^{-1} \delta \rho \delta^{-2} \rho, \\
t_4 &= \delta \rho \delta^{-2}.
\end{align*}
As a consequence, $t_1$, $t_2$, $t_3$ and $t_4$ are elements in $\RC$. 
\end{lem}

\begin{proof} 
We claim that $\rho \delta^{-1} = t_C$, where $C$ is a simple closed curve passing through $p_0$ and $p_3$ as shown in the left part of Figure~\ref{fig:rho-delta}.
To prove the claim, we first check that both $t_C$ and $\rho \delta^{-1}$ fix $a_1$, $a_2$ and $a_4$.
For $\rho \delta^{-1}$, this can be done directly. 
For $t_C$, this is because $C$ is disjoint from these three based loops.
Also, the actions of $\rho \delta^{-1}$ and $t_C$ on $a_3$ are the same; see the middle and right parts of Figure~\ref{fig:rho-delta}.
Thus the Dehn-Nielsen actions of $\rho \delta^{-1}$ and $t_C$ are the same, hence $\rho \delta^{-1} = t_C$.
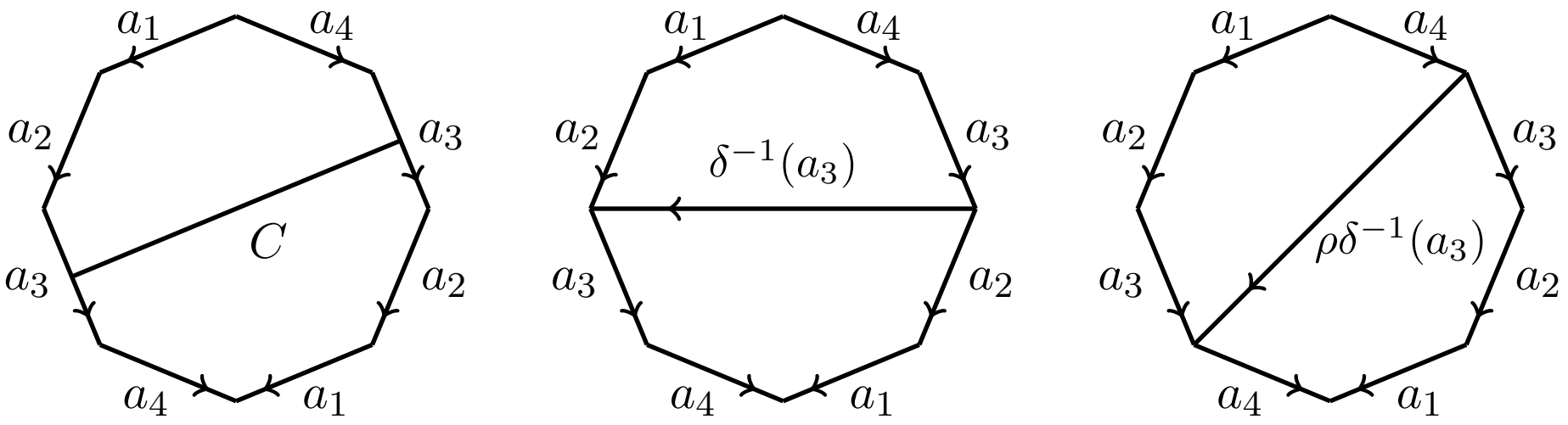
\begin{figure}[h]
\[
\begin{tikzpicture}[scale=0.5]
\coordinate (v1) at (90: 3cm and 3cm);
\coordinate (v2) at (45: 3cm and 3cm);
\coordinate (v3) at (0: 3cm and 3cm);
\coordinate (v4) at (315: 3cm and 3cm);
\coordinate (v5) at (270: 3cm and 3cm);
\coordinate (v6) at (225: 3cm and 3cm);
\coordinate (v7) at (180: 3cm and 3cm);
\coordinate (v8) at (135: 3cm and 3cm);
\tikzset{arrow/.style={ postaction={decorate,decoration={markings,mark=at position 0.8 with {\arrow{>}}}}}}
\draw[arrow] (v1) -- (v2);
\draw[arrow] (v2) -- (v3);
\draw[arrow] (v3) -- (v4);
\draw[arrow] (v4) -- (v5);
\draw[arrow] (v6) -- (v5);
\draw[arrow] (v7) -- (v6);
\draw[arrow] (v8) -- (v7);
\draw[arrow] (v1) -- (v8);
\node at ( 1.5,  2.85) {$a_4$};
\node at ( 3.2,  1.15) {$a_3$};
\node at ( 3.25, -1.15) {$a_2$};
\node at ( 1.4, -3) {$a_1$};
\node at (-1.4, -3) {$a_4$};
\node at (-3.25, -1.15) {$a_3$};
\node at (-3.2,  1.15) {$a_2$};
\node at (-1.5,  2.85) {$a_1$};
\coordinate (vm1) at (67.5: 2.77cm);
\coordinate (vm2) at (22.5: 2.77cm);
\coordinate (vm3) at (337.5: 2.77cm);
\coordinate (vm4) at (292.5: 2.77cm);
\coordinate (vm5) at (247.5: 2.77cm);
\coordinate (vm6) at (202.5: 2.77cm);
\coordinate (vm7) at (157.5: 2.77cm);
\coordinate (vm8) at (112.5: 2.77cm);
\draw (vm2) -- (vm6);
\node at (0.5,-0.5) {$C$};
\end{tikzpicture}
\quad 
\begin{tikzpicture}[scale=0.5]
\coordinate (v1) at (90: 3cm and 3cm);
\coordinate (v2) at (45: 3cm and 3cm);
\coordinate (v3) at (0: 3cm and 3cm);
\coordinate (v4) at (315: 3cm and 3cm);
\coordinate (v5) at (270: 3cm and 3cm);
\coordinate (v6) at (225: 3cm and 3cm);
\coordinate (v7) at (180: 3cm and 3cm);
\coordinate (v8) at (135: 3cm and 3cm);
\tikzset{arrow/.style={ postaction={decorate,decoration={markings,mark=at position 0.8 with {\arrow{>}}}}}}
\draw[arrow] (v1) -- (v2);
\draw[arrow] (v2) -- (v3);
\draw[arrow] (v3) -- (v4);
\draw[arrow] (v4) -- (v5);
\draw[arrow] (v6) -- (v5);
\draw[arrow] (v7) -- (v6);
\draw[arrow] (v8) -- (v7);
\draw[arrow] (v1) -- (v8);
\node at ( 1.5,  2.85) {$a_4$};
\node at ( 3.2,  1.15) {$a_3$};
\node at ( 3.25, -1.15) {$a_2$};
\node at ( 1.4, -3) {$a_1$};
\node at (-1.4, -3) {$a_4$};
\node at (-3.25, -1.15) {$a_3$};
\node at (-3.2,  1.15) {$a_2$};
\node at (-1.5,  2.85) {$a_1$};
\coordinate (vm1) at (67.5: 2.77cm);
\coordinate (vm2) at (22.5: 2.77cm);
\coordinate (vm3) at (337.5: 2.77cm);
\coordinate (vm4) at (292.5: 2.77cm);
\coordinate (vm5) at (247.5: 2.77cm);
\coordinate (vm6) at (202.5: 2.77cm);
\coordinate (vm7) at (157.5: 2.77cm);
\coordinate (vm8) at (112.5: 2.77cm);
\draw[arrow] (v3) -- (v7);
\node at (0,0.7) {\small $\delta^{-1}(a_3)$};
\end{tikzpicture}
\quad
\begin{tikzpicture}[scale=0.5]
\coordinate (v1) at (90: 3cm and 3cm);
\coordinate (v2) at (45: 3cm and 3cm);
\coordinate (v3) at (0: 3cm and 3cm);
\coordinate (v4) at (315: 3cm and 3cm);
\coordinate (v5) at (270: 3cm and 3cm);
\coordinate (v6) at (225: 3cm and 3cm);
\coordinate (v7) at (180: 3cm and 3cm);
\coordinate (v8) at (135: 3cm and 3cm);
\tikzset{arrow/.style={ postaction={decorate,decoration={markings,mark=at position 0.8 with {\arrow{>}}}}}}
\draw[arrow] (v1) -- (v2);
\draw[arrow] (v2) -- (v3);
\draw[arrow] (v3) -- (v4);
\draw[arrow] (v4) -- (v5);
\draw[arrow] (v6) -- (v5);
\draw[arrow] (v7) -- (v6);
\draw[arrow] (v8) -- (v7);
\draw[arrow] (v1) -- (v8);
\node at ( 1.5,  2.85) {$a_4$};
\node at ( 3.2,  1.15) {$a_3$};
\node at ( 3.25, -1.15) {$a_2$};
\node at ( 1.4, -3) {$a_1$};
\node at (-1.4, -3) {$a_4$};
\node at (-3.25, -1.15) {$a_3$};
\node at (-3.2,  1.15) {$a_2$};
\node at (-1.5,  2.85) {$a_1$};
\coordinate (vm1) at (67.5: 2.77cm);
\coordinate (vm2) at (22.5: 2.77cm);
\coordinate (vm3) at (337.5: 2.77cm);
\coordinate (vm4) at (292.5: 2.77cm);
\coordinate (vm5) at (247.5: 2.77cm);
\coordinate (vm6) at (202.5: 2.77cm);
\coordinate (vm7) at (157.5: 2.77cm);
\coordinate (vm8) at (112.5: 2.77cm);
\draw[arrow] (v2) -- (v6);
\node at (1.1,-0.5) {\small $\rho \delta^{-1}(a_3)$};
\end{tikzpicture}
\]
\caption{The simple closed curve $C$ and a proof of $\rho \delta^{-1}(a_3) = t_C(a_3)$. The middle figure depicts the based loop $\delta^{-1}(a_3)$ in $D$, and the right figure depicts $\rho \delta^{-1}(a_3)$.}
\label{fig:rho-delta}
\end{figure}

Now, observe that $C_1 = \rho^2(C)$.
Therefore, $t_1 = \rho^2 t_C \rho^{-2} = \rho^3 \delta^{-1}\rho^{-2}$.
We also have $C_4 = \delta(C)$, so
$t_4 = \delta t_C \delta^{-1} = \delta \rho \delta^{-2}$.
Finally, we have $C_3 = \rho^{-1}(C_4)$ and $C_2 = \rho^{-2}(C_4)$ and hence 
$t_3 = \rho^{-1}t_4 \rho$ and $t_2 = \rho^{-2} t_4 \rho^2$, from which the formulas for $t_3$ and $t_2$ follow.
\end{proof}

By Lemmas~\ref{lem:gen-ti} and \ref{lem:t_i=ro}, we obtain Proposition~\ref{prop:MzRC}.
This completes the proof of Theorem~\ref{thm:RC=M[q]}.

We end this section with the following lemma, which will be used later. 
\begin{lem} \label{lem:1234}
In $\RC = \M[q_D]$, we have 
$t_1 t_2 t_3 t_4 = \rho^2 \delta \rho^2$.
\end{lem}

\begin{proof}
Using Lemma~\ref{lem:t_i=ro} and the relations of Proposition~\ref{prop:ro-rel}, We compute
\begin{align*}
t_1 t_2 t_3 t_4 &= (\rho^3 \delta^{-1} \rho^{-2})(\rho^{-2} \delta \rho \delta^{-2} \rho^2)(\rho^{-1} \delta \rho \delta^{-2} \rho)(\delta \rho \delta^{-2})\\
&=\rho^3 \delta^{-1} \rho^{-4} \delta \rho \delta^{-2} \underline{\rho \delta \rho} \delta^{-2} \underline{\rho \delta \rho} \delta^{-2}\\
&\overset{\text{(RC4)}}{=}
\rho^3 \delta^{-1} \underline{\rho^{-4} \delta} \rho \delta^{-2} (\delta^2 \rho \delta^2 \rho \delta^2) \delta^{-2} (\delta^2 \rho \delta^2 \rho \delta^2) \delta^{-2}\\
&\overset{\text{(RC3)}}{=}
\rho^3 \delta^{-1} (\delta \rho^{-4}) \rho \delta^{-2} \delta^2 \rho \delta^2 \rho \delta^2 \delta^{-2} \delta^2 \rho \delta^2 \rho \delta^2 \delta^{-2} \\
&= \rho \underline{\delta^2 \rho \delta^2 \rho \delta^2} \rho \\
&\overset{\text{(RC4)}}{=}
\rho^2 \delta \rho^2.
\end{align*}
Hence, we obtain the lemma.
\end{proof}

\section{Sufficiency of the relations} \label{sec:suffi}
We show that the relations (RC1) to (RC4) in Proposition~\ref{prop:ro-rel} are sufficient to present the group $\RC$. 
That is, we prove the following:

\begin{thm} \label{thm:suffi}
The relations in Proposition~\ref{prop:ro-rel} is a complete set of relations in $\M$ satisfied by $\rho$ and $\delta$.
In particular, we have the following presentation:
\[
\M[q_D] = \RC = \langle \rho, \delta \mid \text{\rm (RC1), (RC2), (RC3), (RC4)} \rangle.
\]
\end{thm}

The rest of this section is devoted to the proof of this theorem.
Let $\widetilde{\RC}$ be the group defined by the presentation in the statement of the theorem:
\[
\widetilde{\RC}:= \langle \rho, \delta \mid \text{\rm (RC1), (RC2), (RC3), (RC4)} \rangle.
\]
By Proposition~\ref{prop:ro-rel} and Theorem~\ref{thm:RC=M[q]}, we have a surjective group homomorphism
\[
\varphi \colon \widetilde{\RC}
\to \M[q_D], 
\]
and by Lemma~\ref{lem:gen-ti} the group $\M[q_D] = \pi^{-1}(\Mz^*)$ is generated by four Dehn twists $t_1$, $t_2$, $t_3$ and $t_4$.
The following lemma gives the $\varphi$-images of $\rho$ and $\delta$ in terms of $t_i$'s.

\begin{lem} \label{lem:ro=ti}
In $\M[q_D]$, we have 
\begin{align*}
\varphi(\rho) &= t_1 (t_1 t_2 t_3 t_4)^{-4}, \\
\varphi(\delta) &= \varphi(\rho)^{-2} t_1^{-1} \varphi(\rho)^3 = 
\Big(t_1 (t_1 t_2 t_3 t_4)^{-4}\Big)^{-2} t_1^{-1} \Big( t_1 (t_1 t_2 t_3 t_4)^{-4} \Big)^3.
\end{align*}
\end{lem}

\begin{proof}
By Lemmas~\ref{lem:t_i=ro} and \ref{lem:1234}, we have 
$t_1^2 t_2 t_3 t_4 = (\rho^3 \delta^{-1} \rho^{-2})(\rho^2 \delta \rho^2) = \rho^5$.
Hence $\rho = t_1^2 t_2 t_3 t_4 \rho^{-4}$.
As we have seen in the previous section, $\rho^4 = \iota = (t_1 t_2 t_3 t_4)^5$.
Therefore, 
\[
\rho = t_1^2 t_2 t_3 t_4 (t_1 t_2 t_3 t_4)^{-5} 
= t_1 (t_1 t_2 t_3 t_4)^{-4},
\]
which proves the formula for $\varphi(\rho)$.
Since $t_1 = \rho^3 \delta^{-1} \rho^{-2}$ by Lemma~\ref{lem:t_i=ro},
we have $\delta = \rho^{-2} t_1^{-1} \rho^3$. 
The formula for $\varphi(\delta)$ follows from this. 
\end{proof}

For the proof of Theorem~\ref{thm:suffi}, it remains to show that $\varphi$ is injective.
We will construct a map in the other direction by making use of a group presentation of $\M[q_D]$. 
Recall that Artin's braid group $B_5$ has the following presentation 
\[
B_5 = 
\left\langle \sigma_1, \sigma_2, \sigma_3, \sigma_4 \left| 
\begin{array}{l}
\sigma_i \sigma_j = \sigma_j \sigma_i\ (|i-j| \geq 2), \\ 
\sigma_i \sigma_{i+1} \sigma_i = \sigma_{i+1} \sigma_i \sigma_{i+1} \ 
(i=1,2,3)
\end{array}
\right.
\right\rangle.
\]
By Lemma~\ref{lem:gen-ti}, we obtain a presentation of $\M[q_D] = \pi^{-1}(\Mz^*)$: 
\[
\M[q_D] \cong  \langle t_1, t_2, t_3, t_4 \mid
\text{\rm (Q1), (Q2), (Q3), (Q4), (Q5), (Q6), (Q7)} \rangle, 
\]
where the relations (Q1) to (Q7) are given as follows: 
\begin{enumerate}
\item[(Q1)] $t_1 t_3 = t_3 t_1$,
\item[(Q2)] $t_1 t_4 = t_4 t_1$,
\item[(Q3)] $t_2 t_4 = t_4 t_2$,
\item[(Q4)] $t_1 t_2 t_1 = t_2 t_1 t_2$,
\item[(Q5)] $t_2 t_3 t_2 = t_3 t_2 t_3$,
\item[(Q6)] $t_3 t_4 t_3 = t_4 t_3 t_4$,
\item[(Q7)] $(t_1 t_2 t_3 t_4)^{10} = 1$.
\end{enumerate}

Let $\langle t_1, t_2, t_3, t_4 \rangle$ be the free group on four letters $t_1$, $t_2$, $t_3$ and $t_4$.  
By Lemma~\ref{lem:t_i=ro}, we obtain explicit expressions of the Dehn twists $t_i$ as words in $\rho$ and $\delta$. 
Referring to these expressions, we define a homomorphism 
\[
\widetilde{\psi} \colon \langle t_1, t_2, t_3, t_4 \rangle
\to \widetilde{\RC}
\]
by the following formula: 
\[
\widetilde{\psi} \colon
\begin{cases}
t_1 \mapsto \rho^3 \delta^{-1} \rho^{-2}, \\
t_2 \mapsto \rho^{-2} \delta \rho \delta^{-2} \rho^2, \\
t_3 \mapsto \rho^{-1} \delta \rho \delta^{-2} \rho, \\
t_4 \mapsto \delta \rho \delta^{-2}.
\end{cases} 
\] 

The key is the following proposition:

\begin{prop} \label{lem:key} 
The $\widetilde{\psi}$-images of the relations {\rm (Q1)} to {\rm (Q7)} hold in $\widetilde{\RC}$.
Thus $\widetilde{\psi}$ induces a unique group homomorphism
\[
\psi \colon \M[q_D] 
\to \widetilde{\RC}
\]
such that $\psi(t_i) = \widetilde{\psi}(t_i)$ for all $i \in \{1,2,3,4\}$.
\end{prop}

We need a lemma. 

\begin{lem}\label{lem:Dt-rd}
In the group $\widetilde{\RC}$, we have the following relations.
\begin{enumerate}
\item [(P1)]$\widetilde{\psi}(t_4) = \rho^{-1} \delta^2 \rho \delta^2 \rho$.
\item [(P2)]$\widetilde{\psi}(t_3) = \rho^{-2} \delta^2 \rho \delta^2 \rho^2$.
\item [(P3)]$\widetilde{\psi}(t_4) = \rho^{-2} \delta^{-2} \rho \delta \rho^2$.
\item [(P4)]$\widetilde{\psi}(t_2) = \delta^{-2} \rho \delta$.
\item[(P5)]
$\widetilde{\psi}(t_1 t_2 t_3 t_4) = \rho^2 \delta \rho^2$.
\item[(P6)]
$\widetilde{\psi}(t_1 t_2 t_3 t_4)^5 = \rho^4$.
\item[(P7)]
$\rho^2 \delta^3 \rho \delta = \delta \rho \delta^3 \rho^2$.
\end{enumerate} 
\end{lem}

\begin{proof}
First, note that the following relations, which are equivalent to (RC4), hold in $\widetilde{\RC}$:
\begin{align*}
& \text{(RC4)}' \quad \delta^2 \rho \delta^2 = \rho \delta \rho \delta^{-2} \rho^{-1}, \\ 
& \text{(RC4)}'' \quad \delta^2 \rho \delta^2 = \rho^{-1} \delta^{-2} \rho \delta \rho.
\end{align*} 

For (P1), we have
$
\widetilde{\psi}(t_4) = \delta \rho \delta^{-2} 
= (\rho^{-1} \underline{\rho) \delta \rho \delta^{-2} (\rho^{-1}} \rho)
\overset{\text{(RC4)}'}{=} \rho^{-1} (\delta^2 \rho \delta^2) \rho.
$
Since $\widetilde{\psi}(t_3) = \rho^{-1} \widetilde{\psi}(t_4) \rho$, the relation (P2) follows from (P1).

The relation (P3) is obtained from (P1) and ${\rm (RC4)''}$: we have $\widetilde{\psi}(t_4) = \rho^{-1} \underline{\delta^2 \rho \delta^2} \rho$, and applying ${\rm (RC4)}''$ to the underlined part yields (P3). 
For (P4), we have 
\[
\widetilde{\psi}(t_2) = \rho^{-2} \widetilde{\psi}(t_4) \rho^2 
\overset{\text{(P3)}}{=} \underline{\rho^{-2} (\rho^{-2}} \delta^{-2} \rho \delta \underline{\rho^2) \rho^2} 
\overset{\text{(RC3)}}{=} \delta^{-2} \rho \delta.
\]

In Lemma~\ref{lem:1234}, we have shown the equality $t_1t_2t_3t_4 = \rho^2 \delta \rho^2$ in $\RC$.
The proof uses only the relations (RC1) to (RC4) and Lemma~\ref{lem:t_i=ro}, where the latter gives rise to the definition of $\widetilde{\psi}$.
Hence this equality holds in $\widetilde{\RC}$ as well, and we obtain (P5): $\widetilde{\psi}(t_1t_2t_3t_4) = \rho^2 \delta \rho^2$. 

For (P6), we compute 
\begin{align*}
\widetilde{\psi}(t_1 t_2 t_3 t_4)^5 & \overset{\text{(P5)}}{=} 
(\rho^2 \delta \underline{\rho^2)(\rho^2} \delta \underline{\rho^2)(\rho^2} \delta \underline{\rho^2)(\rho^2} \delta \underline{\rho^2)(\rho^2} \delta \rho^2) \\
&\overset{\text{(RC3), (RC1)}}{=}
\rho^2 \underline{\delta^5} \rho^2 
\overset{\text{(RC2)}}{=}\rho^4.
\end{align*}

For (P7), first we compute
$\delta^2 \rho \delta^2 \overset{\text{(RC4)}''}{=} \rho^{-1} \underline{\delta^{-2}}\rho \delta \rho \overset{\text{(RC2)}}{=} \rho^{-1} \delta^3 \rho \delta \rho$, and hence $\rho \delta^2 \rho \delta^2 \rho^{-1} = \delta^3 \rho \delta$.
Using this relation, we compute 
\begin{align*}
\rho^2 \underline{\delta^3 \rho \delta} &= 
\rho^2 (\rho \underline{\delta^2 \rho \delta^2} \rho^{-1}) 
\overset{\text{(RC4)}'}{=} 
\underline{\rho^{3} (\rho \delta \rho \delta^{-2}} \rho^{-1}) \rho^{-1} 
\overset{\text{(RC3)}}{=} (\delta \rho \underline{\delta^{-2}} \rho^4) \rho^{-2} \\ & \overset{\text{(RC2)}}{=} 
\delta \rho \delta^3 \rho^2.
\end{align*}
This completes the proof of the lemma.
\end{proof}

\begin{proof}[Proof of Proposition~\ref{lem:key}] 
We show that the $\widetilde{\psi}$-images of the relations {\rm (Q1)} to {\rm (Q7)} hold in the group $\widetilde{\RC}$.
We will use not only the defining relations (RC1) to (RC4) of $\widetilde{\RC}$, but also the relations (P1) to (P7) established in Lemma~\ref{lem:Dt-rd}.

We begin with the relation (Q1). 
We have $\widetilde{\psi} (t_1 t_3) = \widetilde{\psi} (t_3 t_1)$, since 
\begin{align*}
\widetilde{\psi} (t_1 t_3)
&\overset{\text{(P2)}}{=} (\rho^3 \underline{\delta^{-1} \rho^{-2})(\rho^{-2}} \delta^2 \rho \delta^2 \rho^2) 
\overset{\text{(RC3)}}{=} 
\rho^3 (\rho^{-4} \delta^{-1}) \delta^2 \rho \delta^2 \rho^2 
= \rho^{-1} \delta \rho \delta^2 \rho^2, \\
\widetilde{\psi} (t_3 t_1)
&= (\rho^{-1}\delta \rho \delta^{-2} \underline{\rho)(\rho^3 \delta^{-1}} \rho^{-2}) 
\overset{\text{(RC3)}}{=} 
\rho^{-1}\delta \rho \underline{\delta^{-2} (\delta^{-1}} \rho^4) \rho^{-2} \\
&\overset{\text{(RC2)}}{=} 
\rho^{-1} \delta \rho \delta^2 \rho^2.
\end{align*}

For the relation (Q2), we have $\widetilde{\psi}(t_1t_4) = \widetilde{\psi}(t_4t_1)$, since 
\begin{align*}
\widetilde{\psi}(t_1 t_4) 
&\overset{\text{(P3)}}{=} (\rho^3 \underline{\delta^{-1} \rho^{-2})(\rho^{-2}} \delta^{-2} \rho \delta \rho^2) 
\overset{\text{(RC3)}}{=} 
\rho^3 (\rho^{-4} \underline{\delta^{-1}) \delta^{-2}} \rho \delta \rho^2 \\
&\overset{\text{(RC2)}}{=} 
\rho^{-1} \delta^2 \rho \delta \rho^2, \\
\widetilde{\psi}(t_4 t_1) &\overset{\text{(P1)}}{=} (\rho^{-1}\delta^2 \rho \delta^2 \underline{\rho)(\rho^3 \delta^{-1}} \rho^{-2}) \overset{\text{(RC3)}}{=} 
\rho^{-1} \delta^2 \rho \delta^2 (\delta^{-1} \rho^4) \rho^{-2}
= \rho^{-1} \delta^2 \rho \delta \rho^2.
\end{align*}

For the relation (Q3), we compute 
\[
\widetilde{\psi}(t_2t_4) \overset{\text{(P4)}}{=} (\underline{\delta^{-2}} \rho \delta) (\delta \rho \underline{\delta^{-2})} 
\overset{\text{(RC2)}}{=} (\delta \underline{\delta^2) \rho \delta^2 \rho (\delta^2} \delta) 
\overset{\text{(RC4)}}{=} \delta \rho \delta \rho \delta
\]
and 
$
\widetilde{\psi}(t_4t_2) \overset{\text{(P4)}}{=} (\delta \rho \underline{\delta^{-2})(\delta^{-2}} \rho \delta) \overset{\text{(RC2)}}{=} \delta \rho \delta \rho \delta
$.
Hence, $\widetilde{\psi}(t_2t_4) = \widetilde{\psi}(t_4t_2)$.

For the relation (Q4), we have $\widetilde{\psi} (t_1 t_2 t_1)=\widetilde{\psi} (t_2 t_1 t_2)$, since 
\begin{align*}
\widetilde{\psi} (t_1 t_2 t_1)
&= (\rho^3 \underline{\delta^{-1} \rho^{-2})(\rho^{-2}} \delta \rho \delta^{-2} \rho^2)(\rho^3 \delta^{-1} \rho^{-2})\\ 
&\overset{\text{(RC3)}}{=} 
\rho^3 (\rho^{-4} \delta^{-1}) \delta \rho \delta^{-2} \rho \underline{\rho^4 \delta^{-1}} \rho^{-2} \\
&\overset{\text{(RC3)}}{=} 
\rho^3 (\rho^{-4} \delta^{-1}) \delta \rho \delta^{-2} \rho (\delta^{-1} \rho^4) \rho^{-2} \\
&= \delta^{-2} \rho \delta^{-1} \rho^2, \\
\widetilde{\psi} (t_2 t_1 t_2)
&\overset{\text{(P4)}}{=} (\delta^{-2} \rho \delta)(\rho^3 \delta^{-1} \underline{\rho^{-2})(\rho^{-2} \delta} \rho \delta^{-2} \rho^2) \\
&\overset{\text{(RC3)}}{=} 
\delta^{-2} \rho \delta \rho^3 \delta^{-1} (\delta \rho^{-4}) \rho \delta^{-2} \rho^2 \\
&= \delta^{-2} \rho \delta^{-1} \rho^2.
\end{align*}

We consider the relations (Q5) and (Q6).
We first deal with (Q6): 
\begin{align*}
\widetilde{\psi} (t_3 t_4 t_3)
&\overset{\text{(P1)}}{=} (\rho^{-1} \delta \rho \delta^{-2} \rho)(\rho^{-1} \delta^2 \rho \delta^2 \rho)(\rho^{-1} \delta \rho \delta^{-2} \rho)\\
&=\rho^{-1} \delta \rho^2 \delta^3 \rho \underline{\delta^{-2}} \rho \\
&\overset{\text{(RC2)}}{=}
\rho^{-1} \delta \underline{\rho^2 \delta^3 \rho (\delta} \delta^2) \rho \\
&\overset{\text{(P7)}}{=}
\rho^{-1} \delta (\delta \rho \delta^3 \rho^2) \delta^2 \rho \\
&= \rho^{-1} \delta^2 \rho \delta^3 \rho^2 \delta^2 \rho, \\
\widetilde{\psi} (t_4 t_3 t_4)
&\overset{\text{(P1)}}{=} (\rho^{-1} \delta^2 \rho \delta^2 \rho)(\rho^{-1} \delta \rho \delta^{-2} \rho)(\rho^{-1} \delta^2 \rho \delta^2 \rho)\\
&= \rho^{-1} \delta^2 \rho \delta^3 \rho^2 \delta^2 \rho.
\end{align*}
Hence $\widetilde{\psi} (t_3 t_4 t_3) = \widetilde{\psi} (t_4 t_3 t_4)$.
For (Q5), notice that $\widetilde{\psi}(t_2) = \rho^{-1} \widetilde{\psi}(t_3) \rho$ and $\widetilde{\psi}(t_3) = \rho^{-1} \widetilde{\psi}(t_4) \rho$.
Thus, 
\[
\widetilde{\psi}(t_2 t_3 t_2) = \rho^{-1} \widetilde{\psi}(t_3 t_4 t_3) \rho
= \rho^{-1} \widetilde{\psi}(t_4 t_3 t_4) \rho
= \widetilde{\psi}(t_3t_2t_3).
\]

Finally, we consider the relation (Q7).
We compute 
\[
\widetilde{\psi}((t_1 t_2 t_3 t_4)^{10}) 
= \left(\widetilde{\psi}(t_1 t_2 t_3 t_4)^5 \right)^2 
\overset{\text{(P6)}}{=} \rho^8 
\overset{\text{(RC1)}}{=} 1. 
\]
This completes the proof of Proposition~\ref{lem:key}.
\end{proof}

\begin{lem} \label{lem:psiphi}
$\psi \circ \varphi = {\rm id}$.
In particular, $\varphi$ is injective.
\end{lem}

\begin{proof}
It is sufficient to check that $\psi (\varphi(\rho)) = \rho$ and $\psi (\varphi(\delta)) = \delta$.
We use formulas (P5) and (P6) in Lemma~\ref{lem:Dt-rd}. 
For the first equation, we compute 
\begin{align*}
\psi (\varphi(\rho)) 
&= \psi (t_1 (t_1 t_2 t_3 t_4)^{-4})
= \psi \big( t_1 (t_1t_2t_3t_4)(t_1t_2t_3t_4)^{-5} \big) \\
& \overset{\text{(P5), (P6)}}{=}
\rho^3 \delta^{-1} \rho^{-2} (\rho^2 \delta \rho^2) \rho^{-4} = \rho.
\end{align*}
For the second equation, we compute 
$\psi (\varphi(\delta)) 
= \psi(\varphi(\rho)^{-2} t_1^{-1} \varphi(\rho)^3) 
= \rho^{-2}(\rho^3 \delta^{-1} \rho^{-2})^{-1} \rho^3
= \delta$.
\end{proof}

This completes the proof of Theorem~\ref{thm:suffi}.

\begin{rem}
We have the following short exact sequence:
\[
1 \to \pi_1(\Sigma) \to \Mp \overset{\mathcal{F}}{\to} \M \to 1
\]
(see \cite[Section~4.2]{FM}).
We view $\rho$ and $\delta$ as elements in $\Mp$, and let $\RC'$ be the subgroup of $\Mp$ generated by these elements.
By Proposition~\ref{prop:ro-rel}, the relations (RC1) to (RC4) also hold in $\Mp$.
As a corollary of Theorem~\ref{thm:suffi}, we obtain $\RC' \cong \RC$, or equivalently, $\RC' \cap \pi_1(\Sigma) = \{ 1\}$.
\end{rem}

\subsection*{Acknowledgments}
The authors thank Yasushi Kasahara for letting them know of a work of Bigelow and Budney. 
S.H. was supported by JSPS KAKENHI Grant Number 24K06746.
Y.K. was supported by JSPS KAKENHI Grant Numbers 23K03121, 24K00520 and 26H01994.
G.N. was supported by JSPS KAKENHI Grant Number 23K03138.

\subsection*{AI declaration}
AI tools were used solely for language editing.

\end{document}